\documentclass{amsart}
\usepackage[margin=1in]{geometry}
\usepackage[foot]{amsaddr}

\usepackage{amsmath,amssymb,amsthm}
\usepackage{datenumber}

\usepackage[dvipsnames]{xcolor}
\usepackage{graphicx}

\newcounter{dateone}\newcounter{datetwo}%
\newcommand{\daydifftoday}[3]{%
\setmydatenumber{dateone}{\the\year}{\the\month}{\the\day}%
\setmydatenumber{datetwo}{#1}{#2}{#3}%
\addtocounter{datetwo}{-\thedateone}%
\thedatetwo
}

\usepackage[hypertexnames=false,colorlinks=true,breaklinks=true,bookmarks=true,urlcolor=blue,citecolor=black,linkcolor=blue,bookmarksopen=false,draft=false]{hyperref}
\usepackage{xurl}
\newcommand{\Real}{\mathbb R}

\DeclareMathOperator{\ldet}{ldet}
\DeclareMathOperator{\Diag}{Diag}
\DeclareMathOperator{\diag}{diag}
\DeclareMathOperator{\Trace}{Trace}
\DeclareMathOperator{\rank}{rank}

\newcommand{\e}{\mathbf{e}}

\theoremstyle{plain}
\newtheorem{theorem}{Theorem}
\newtheorem{lemma}[theorem]{Lemma}
\newtheorem{proposition}[theorem]{Proposition}
\newtheorem{corollary}[theorem]{Corollary}
\newtheorem{definition}[theorem]{Definition}

\theoremstyle{remark}
\newtheorem{remark}[theorem]{Remark}

\makeatletter
\renewcommand*{\top}{%
  {\mathpalette\@transpose{}}%
}
\newcommand*{\@transpose}[2]{%
  \raisebox{\depth}{$\m@th#1\scriptscriptstyle\mathsf{T}$}%
}
\makeatother

\title[Maximizing absolute subdeterminants]{Maximizing absolute subdeterminants: reductions to maximum-entropy sampling and the linx bound}

\author{Kurt Anstreicher}
\address{K. Anstreicher: University of Iowa, kurt-anstreicher@uiowa.edu}

\author{Marcia Fampa}
\address{M. Fampa: Universidade Federal do Rio de Janeiro, fampa@cos.ufrj.br}

\author{Jon Lee}
\address{J. Lee: University of Michigan, jonxlee@umich.edu}

\author{Yongchun Li}
\address{Y. Li: The Chinese University of Hong Kong, Shenzhen, yongchunli@cuhk.edu.cn}

\author{\rm Gabriel Ponte}
\address{G. Ponte: University of Michigan, gabponte@umich.edu}

\begin{document}

\begin{abstract}
We study the \emph{maximum absolute-determinant problem} (MADP): given $C\in\mathbb{R}^{m\times n}$ and $s\le\rank(C)$, find an
$s\times s$ submatrix $C[S,T]$ maximizing $\lvert\det C[S,T]\rvert$; and its symmetric variant MADP-sym, where $C$ is symmetric (possibly
indefinite) and $S=T$. For positive-semidefinite $C$, MADP-sym is the maximum-entropy sampling problem (MESP).
Following common usage, we call $\lvert\det C[S,T]\rvert$ the \emph{volume} of $C[S,T]$. MADP arises in several applications. Local-search approximation algorithms for sparse (1-norm-minimizing) reflexive and symmetric
reflexive generalized inverses of a rank-$r$ matrix locally maximize the absolute determinant over $r\times r$ submatrices ($s=r$); in
cross (skeleton) approximation, a maximum-volume $s\times s$ submatrix of a matrix of larger rank yields a quasi-optimal rank-$s$
approximation ($s<r$); and maximum-volume selection is used, e.g., for rating elicitation in recommender systems.

For $s=\rank(C)$, we show that MADP decomposes exactly into two instances of MESP (in fact, of ``pure 0/1 D-optimality''), and MADP-sym
into one; in particular, the local searches for generalized inverses are local searches for MESP. For general $s\le\rank(C)$, we show
that the linx relaxation for MESP extends to MADP-sym and MADP with no definiteness assumption, leading for MADP to a convex family of
mixing bounds; and, via the Cauchy--Binet formula, that every MESP upper bound yields upper bounds for MADP and MADP-sym, through the
positive-semidefinite matrices $(CC^\top)^{1/2}$, $(C^\top C)^{1/2}$ and $|C|$, with equality when $s=\rank(C)$. The latter also gives a short
proof that a maximum-volume submatrix of a positive-semidefinite matrix can be chosen to be principal. We also show that the Cauchy--Binet inequality is tight for each fixed pair $(S,T)$ under a suitable factorization, that MADP,
MADP-sym and MESP are hard to approximate within $c^s$ even when $s=\rank(C)$, and that MADP admits a polynomial-time approximation
algorithm with an explicit guarantee. Our experiments show that global
optimization can noticeably improve the generalized inverses on dense matrices, that in cross approximation larger volume tends to give
smaller approximation error, and that a branch-and-bound algorithm based on our bounds solves sparse random and some kernel instances
with $s<\rank(C)$ to optimality.
\end{abstract}

\maketitle





\section{Introduction}\label{sec:intro}

For $C\in\mathbb{R}^{m\times n}$, $M:=\{1,\ldots,m\}$ and $N:=\{1,\ldots,n\}$, and for $S\subseteq M$ and $T\subseteq N$, we write $C[S,T]$ for the submatrix of $C$
with row indices $S$ and column indices $T$. We study the \emph{maximum absolute-determinant problem}
\begin{equation}\tag{\textup{MADP}}\label{MADP}
\max \left\{\log \lvert\det (C[S,T])\rvert  ~:~ S\subseteq M,~T\subseteq N,~ |S|=|T|=s\right\},
\end{equation}
where $s\leq \rank(C)$ (so that the optimal value is finite),
and its symmetric variant
\begin{equation}\tag{\textup{MADP-sym}}\label{MADP-sym}
\max \left\{\log\lvert\det (C[S,S])\rvert  ~:~ S\subseteq N,~|S|=s\right\},
\end{equation}
where $C\in\mathbb{R}^{n\times n}$ is symmetric but possibly indefinite, and we assume that $C$ has a nonsingular $s\times s$ principal
submatrix (so that the optimal value is finite). For symmetric $C$ this holds for $s=\rank(C)$, but not necessarily for $s<\rank(C)$: for
example, $\big(\begin{smallmatrix}0&1\\1&0\end{smallmatrix}\big)$ has rank $2$ but no nonsingular $1\times1$ principal submatrix.
The logarithm is irrelevant for maximization, but convenient for developing concave upper-bounding functions.
Throughout, $r:=\rank(C)$.
Following common usage in numerical linear algebra, we call $\lvert\det C[S,T]\rvert$ the \emph{volume} of $C[S,T]$ (for a square
matrix, it is the volume of the parallelepiped spanned by its rows); so \ref{MADP} asks for a \emph{maximum-volume} $s\times s$ submatrix.

\medskip
\noindent{\bf Motivation.}
Our original interest in these problems comes from sparse generalized inverses. For a rank-$r$ matrix $A$, any nonsingular
$r\times r$ submatrix $A[S,T]$ yields a reflexive generalized inverse with at most $r^2$ nonzeros, by placing
$A[S,T]^{-1}$ in the transposed position and zeros elsewhere; and if $\lvert\det A[S,T]\rvert$ is
locally maximal under interchanges of a single row or column, this generalized inverse has 1-norm within a factor of
(about) $r^2$ of the minimum (see \cite{FampaLee2018ORL}). Analogous results hold for symmetric reflexive generalized
inverses of symmetric $A$, using principal submatrices (see \cite{XFLPsiam}), and these local searches have been studied
experimentally (see \cite{FLPXjogo}). In the language above, they are local-search heuristics for \ref{MADP} and
\ref{MADP-sym} with $C:=A$ and $s:=r$, and it is natural to ask whether a \emph{global} maximizer is
attainable and whether it yields sparser or smaller-norm generalized inverses.

A second, well-established, source of instances is cross (skeleton) approximation in numerical linear algebra. If $C[S,T]$ has
maximum volume among $s\times s$ submatrices, then the corresponding cross approximation of $C$ satisfies
\[
\lVert C-C[\cdot,T]\,C[S,T]^{-1}C[S,\cdot]\rVert_{\max}\le(s+1)\,\sigma_{s+1}(C)
\]
(see \cite{GoreinovTyrtyshnikov2001}); here typically
$s<\rank(C)$. Maximum-volume selection, usually by the local-search ``maxvol'' algorithm (see \cite{maxvol2010}), is a workhorse of cross
approximation of matrices and tensors, and it has also been used, e.g., for rating elicitation in recommender systems, where a seed set
of items is chosen by maximizing the volume of a submatrix of a factor of the rating matrix (see \cite{Fonarev2016}). In all of these
applications, only local maximizers are computed in practice.

\medskip
\noindent{\bf Maximum-entropy sampling.}
If $C$ is symmetric positive semidefinite, then \ref{MADP-sym} is the well-known (Gaussian case of the)
\emph{maximum-entropy sampling problem}
\begin{equation}\tag{\textup{MESP}}\label{MESP}
\max \left\{\ldet (C[S,S]) ~:~ S\subseteq N,~|S|=s\right\},
\end{equation}
where $\ldet$ denotes the natural logarithm of the determinant (no absolute value is needed).
In the Gaussian case, $\ldet (C[S,S])$ is, up to an additive constant, the differential entropy
(see \cite{Shannon}) of a random vector with covariance matrix $C[S,S]$, so \ref{MESP} seeks a ``most
informative'' $s$-subvector of a Gaussian $n$-vector (see \cite{SW}). \ref{MESP} is NP-hard (see \cite{KLQ}),
and moderate-sized instances are solved exactly by branch-and-bound (B\&B) using strong convex relaxations;
see \cite{FLbook} for a comprehensive treatment. One of the most effective relaxations
(see, e.g., \cite{FactPaper}) is the \emph{(scaled) \textup{linx} bound} of \cite{Kurt_linx}: for $\gamma>0$,
\begin{equation}\tag{\textup{linx}}\label{linx}
\textstyle \frac{1}{2}\max \left\{ \ldet\left(\gamma C\Diag(x)C+\Diag(\e-x)\right)-s\log \gamma ~:~ \e^\top x=s,~ x\in[0,1]^n \right\}.
\end{equation}

\medskip
\noindent{\bf Our message.}
The answer to the question of what global optimization can offer turns out to depend on whether $s=r$ or $s<r$.
\begin{itemize}
\item[(i)] \emph{When $s=\rank(C)$, which is the case in the generalized-inverse application, instances of \ref{MADP} and \ref{MADP-sym} reduce to instances of \ref{MESP}.}
Writing $C=FG^\top$ with $r$ columns in each factor, $\lvert\det C[S,T]\rvert=\lvert\det F[S,\cdot]\rvert\cdot\lvert\det G[T,\cdot]\rvert$, so \ref{MADP}
separates into two \ref{MESP} instances, with the positive-semidefinite matrices $FF^\top$ and $GG^\top$; similarly
\ref{MADP-sym} is one \ref{MESP} instance. Hence the local searches of \cite{FampaLee2018ORL,XFLPsiam} are, in fact,
local searches for \ref{MESP}, and global optima can be computed with existing \ref{MESP} B\&B technology.
\item[(ii)] \emph{When $s<\rank(C)$, the problems are genuinely new}, and the matrices involved are indefinite or nonsymmetric,
so the positive-semidefinite structure exploited by most \ref{MESP} bounds is lost.
Some bounds survive: because $C[S,T]$ is a submatrix of $C$, its singular values are bounded by those of $C$
(see \cite{Thompson1972}), so $\log\lvert\det C[S,T]\rvert\le\sum_{i=1}^s\log\sigma_i(C)$, an analogue of the spectral bound
for \ref{MESP} (Proposition~\ref{prop:sv}); and, for \ref{MADP-sym} with nonsingular $C$, complementation via Jacobi's
identity remains valid. But bounds built on a Gram factorization of $C$, or on Hadamard products with $C$
(e.g., factorization and BQP bounds; see \cite{FLbook}), do not extend directly.
The linx bound, however, involves $C$ only through $C\Diag(x)C^\top$, which is positive semidefinite for \emph{any} $C$,
and we show that it extends to both problems with no definiteness assumption; in our experiments it is far stronger
than the singular-value bound.
Moreover, although factorization and BQP bounds do not apply \emph{directly}, they apply indirectly: via the Cauchy--Binet formula,
every \ref{MESP} bound yields bounds for both problems, through the positive-semidefinite matrices $(CC^\top)^{1/2}$,
$(C^\top C)^{1/2}$ and the matrix absolute value $|C|$, with equality when $s=\rank(C)$ (Corollary~\ref{cor:cb}).
\end{itemize}

\medskip
\noindent {\bf Literature.}
Maximizing the absolute value of a subdeterminant, i.e., the volume of a submatrix, has a long history.
Knuth studied semioptimal bases, i.e., $r\times r$ submatrices whose absolute determinant cannot
be increased by more than a fixed factor by a single interchange (see \cite{Knuth1985}); this is exactly the local-optimality notion
underlying the algorithms recalled in Section~\ref{sec:approx}.
The maximal-volume principle of cross approximation goes back to pseudo-skeleton approximation (see
\cite{GoreinovZamarashkinTyrtyshnikov1997,GoreinovTyrtyshnikov2001}); the ``maxvol'' local search, which interchanges rows of a tall
matrix exactly as in Section~\ref{sec:approx}, is also used for cross approximation of tensors via TT-cross (see
\cite{OseledetsTyrtyshnikov2010,Savostyanov2014}), and rectangular variants have been applied to recommender systems, wireless
communications, preconditioning, and optimal experimental design (see \cite{MikhalevOseledets2018}).
For symmetric positive-semidefinite (and for diagonally dominant) $C$, a maximum-volume $s\times s$ submatrix can always be chosen to be
principal (see \cite{CortinovisKressnerMassei2020}); in our terms, for positive-semidefinite $C$, \ref{MADP} and \ref{MADP-sym}
(i.e., \ref{MESP}) have the same optimal value (see Corollary~\ref{cor:ckm} for a short proof).
On the complexity side, selecting $s$ columns of maximum volume is NP-hard and does not admit a PTAS
(see \cite{CivrilMagdon2009}), and it is in fact hard to approximate within a factor exponential in $s$ (see \cite{CivrilMagdon2013}).
The maximum $d\times d$ subdeterminant of a $d\times n$ matrix of rank $d$ (which is \ref{MADP} with $s=m=\rank(C)$, so
that all rows are chosen) can be approximated within $O(\log d)^{d/2}$ but not within
$c^d$ for some $c>1$, unless $\mathrm{P}=\mathrm{NP}$ (see \cite{DiSumma2015}); and \ref{MESP} with positive-semidefinite $C$ of rank at least $s$ can be approximated within
$e^{s+o(s)}$ (see \cite{Nikolov}).
For exact solution of \ref{MESP}, and for the linx bound in particular, see \cite{KLQ,Kurt_linx,FactPaper,FLbook}.
We are not aware of prior work on exact (B\&B) methods for maximum-volume submatrix selection, or on
\ref{MESP}-type bounds for indefinite or nonsymmetric data.

\medskip
\noindent {\bf Organization and contributions.}
In Section~\ref{sec:approx} we recall the approximation results for sparse (symmetric) reflexive generalized inverses.
In Section~\ref{sec:s=r} we prove the reduction of \ref{MADP} and \ref{MADP-sym} with $s=\rank(C)$ to \ref{MESP}
(Theorem~\ref{thm:sr}) and draw consequences for the local searches, for complexity (Proposition~\ref{prop:hard}), and for global
optimization.
In Section~\ref{sec:general} we treat general $s\le\rank(C)$. We give an elementary identity (Lemma~\ref{lem:key})
expressing $(\det C[S,T])^2$ as a linx-type determinant for arbitrary $C$, and deduce that \ref{linx} is a valid bound
for \ref{MADP-sym}. For \ref{MADP}, we show that the natural symmetric embedding of $C$ yields a bound that
decouples into a row bound and a column bound, all members of a convex family of mixing bounds
(Theorem~\ref{thm:family}). We show that every \ref{MESP} bound yields bounds for \ref{MADP} and \ref{MADP-sym}
via the Cauchy--Binet formula (Theorem~\ref{thm:cb} and Corollary~\ref{cor:cb}), which also gives a short proof of a result of
\cite{CortinovisKressnerMassei2020} (Corollary~\ref{cor:ckm}), and that the Cauchy--Binet inequality is tight for each $(S,T)$
under a suitable factorization (Theorem~\ref{thm:exact}). We also derive a polynomial-time approximation algorithm for \ref{MADP}
(Proposition~\ref{prop:approx}), and we combine the bounds in a B\&B algorithm for $s<r$ (Section~\ref{sec:bb}).
In Section~\ref{sec:experiments} we report numerical experiments: on global versus local optimization for generalized inverses
($s=r$), on the strength of the various bounds, on cross approximation of kernel matrices, and on the B\&B. In
Section~\ref{sec:outlook} we discuss further directions.

\medskip
\noindent{\bf Further notation.}
We let $\e$ denote an all-ones vector of appropriate dimension.
For $x \in \{0,1\}^n$, $\mathcal{S}(x)$ denotes the support of $x$. $\Diag(x)$ is the diagonal matrix with
diagonal $x\in\mathbb{R}^n$, and $\diag(X)$ is the vector of diagonal entries of $X\in\mathbb{R}^{n\times n}$.
For a matrix $X$, $X[S,\cdot]$ and $X[\cdot,T]$ denote the submatrices formed by the rows indexed by $S$ and the columns indexed by $T$,
respectively; in particular, $I[\cdot,T]$ consists of the columns of an identity matrix indexed by $T$.
For a symmetric positive-semidefinite matrix, $\ldet$ is the log of its determinant (taken as $-\infty$ if the determinant is $0$).
For $X\in\mathbb{R}^{m\times n}$, $\sigma_1(X)\ge\sigma_2(X)\ge\cdots\ge\sigma_{\min\{m,n\}}(X)\ge0$ denote its singular values, so that
$\sigma_i(X)>0$ exactly for $i\le\rank(X)$; $\lVert X\rVert_1:=\sum_{i,j}\lvert X_{ij}\rvert$ and $\lVert X\rVert_{\max}:=\max_{i,j}\lvert X_{ij}\rvert$
are the entrywise $1$-norm and maximum norm.


\section{Motivation: approximation algorithms for 1-norm-minimizing generalized inverses}\label{sec:approx}

Our motivation for considering \ref{MADP} and \ref{MADP-sym} comes from local-search approximation algorithms
for (i) a 1-norm-minimizing reflexive generalized inverse of a rank-$r$ matrix $A\in\mathbb{R}^{m\times n}$, and
(ii) a 1-norm-minimizing symmetric reflexive generalized inverse of a rank-$r$ symmetric matrix $A\in\mathbb{R}^{n\times n}$.

\begin{definition}[see \cite{Penrose}]\label{def:mpp}
For a square invertible diagonal matrix $\Sigma$, the Moore--Penrose (M-P) pseudoinverse is $\Sigma^{\dag}:=\Sigma^{-1}$.
For a rank-$r>0$ matrix $A=U\Sigma V^\top$ given by its compact singular-value decomposition
($U\in\mathbb{R}^{m\times r}$, $\Sigma\in\mathbb{R}^{r\times r}$, $V\in\mathbb{R}^{n\times r}$),
the \emph{M-P pseudoinverse} is $A^{\dag}:=V\Sigma^{-1}U^\top$. Finally, $0^\dag_{m\times n}:=0_{n\times m}\,$.
\end{definition}

\begin{theorem}[\cite{Penrose}]\label{thm:mp}
For $A\in\mathbb{R}^{m \times n}$, $A^{\dag}$ is the unique $H\in\mathbb{R}^{n \times m}$ satisfying:
\begin{align}
& AHA = A, \label{P1} \tag{\textup{P1}}\\
& HAH = H, \label{P2} \tag{\textup{P2}}\\
& (AH)^\top  = AH, \label{P3} \tag{\textup{P3}}\\
& (HA)^\top  = HA. \label{P4} \tag{\textup{P4}}
\end{align}
\end{theorem}
A \emph{generalized inverse} of $A$ is any $H$ satisfying \ref{P1}; it is \emph{reflexive} if it also satisfies
\ref{P2}. Every generalized inverse $H$ of $A$ has $\rank(H)\geq \rank(A)$, with equality if and only if $H$ is reflexive.
Following \cite{XFLPsiam}, a generalized inverse $H$ of $A$ is \emph{ah-symmetric} if it also satisfies \ref{P3}, i.e., if $AH$ is
symmetric; ah-symmetric generalized inverses are useful for solving least-squares problems.

\begin{theorem}[\cite{FampaLee2018ORL}]\label{rbyrsol}
For $A\in\mathbb{R}^{m\times n}$, let $r:=\rank(A)$, and let $\tilde{A}:=A[S,T]$ be \emph{any} nonsingular
$r\times r$ submatrix of $A$. Let $H\in\mathbb{R}^{n\times m}$ be zero, except for $H[T,S]:=\tilde{A}^{-1}$.
Then $H$ (which has at most $r^2$ nonzeros) is a reflexive generalized inverse of $A$.
\end{theorem}

For $\epsilon\ge0$, a nonsingular $A[S,T]$ is a \emph{$(1+\epsilon)$-local maximizer} of the absolute determinant if no $A[S',T']$ in
the ``2-opt'' neighborhood
\[
\{[S',T] ~:~ |S'|=|S|,~|S'\Delta S|=2\} \cup \{[S,T'] ~:~ |T'|=|T|,~|T'\Delta T|=2\}
\]
has $\lvert\det A[S',T']\rvert>(1+\epsilon)\lvert\det A[S,T]\rvert$.

\begin{theorem}[{\cite{FampaLee2018ORL}; see also \cite[Remark 2.9]{XFLPsiam}}]\label{thm:approx}
For $A\in \mathbb{R}^{m\times n}$, let $r:=\rank(A)$. Choose $\epsilon\geq 0$, and let $\tilde{A}:=A[S,T]$ be a
$(1+\epsilon)$-local maximizer of the absolute determinant over the $r\times r$ nonsingular submatrices of $A$.
The matrix $H$ constructed from $\tilde{A}$ by Theorem~\ref{rbyrsol} is a reflexive generalized inverse
(with at most $r^2$ nonzeros) satisfying $\lVert  H \rVert_1 \leq r^2(1+\epsilon)^2 \lVert  H_{opt} \rVert_1\,$,
where $H_{opt}$ is a 1-norm-minimizing generalized inverse of $A$.
\end{theorem}

\begin{theorem}[\cite{XFLPsiam}]\label{thm:symconstruction}
For a symmetric $A\in\mathbb{R}^{n\times n}$, let $r:= \rank(A)$, and let $\tilde{A}:=A[S,S]$ be any nonsingular
$r \times r$ principal submatrix of $A$. Let $H\in\mathbb{R}^{n\times n}$ be zero, except for $H[S,S]:=\tilde{A}^{-1}$.
Then $H$ (which has at most $r^2$ nonzeros) is a symmetric reflexive generalized inverse of $A$.
\end{theorem}

In the next theorem, $(1+\epsilon)$-local maximality of a principal submatrix $A[S,S]$ is defined in the same way, with respect to the
neighborhood $\{[S',S'] ~:~ |S'|=|S|,~|S'\Delta S|=2\}$.

\begin{theorem}[\cite{XFLPsiam}]\label{thm:symapprox}
For a symmetric $A\in\mathbb{R}^{n\times n}$, let $r:=\rank(A)$. Choose $\epsilon\ge0$, and let $\tilde{A}:=A[S,S]$ be a
$(1+\epsilon)$-local maximizer of the absolute determinant over the $r\times r$ nonsingular principal submatrices of $A$.
The matrix $H$ constructed from $\tilde{A}$ by Theorem~\ref{thm:symconstruction} is a symmetric reflexive generalized
inverse (with at most $r^2$ nonzeros) satisfying $\lVert H\rVert_1\le r^2(1+\epsilon)\lVert H_{opt}\rVert_1\,$,
where $H_{opt}$ is a 1-norm-minimizing generalized inverse of $A$ (and hence also
$\lVert H\rVert_1\le r^2(1+\epsilon)\lVert H^{r}_{opt}\rVert_1\,$, where $H^{r}_{opt}$ is a 1-norm-minimizing symmetric reflexive generalized inverse of $A$).
\end{theorem}
The statement in \cite[Theorem 2.6]{XFLPsiam} compares $H$ with $H^{r}_{opt}\,$, but its proof establishes the stronger comparison of $H$ with $H_{opt}\,$.
The proof of Theorem~\ref{thm:approx} given in \cite{FampaLee2018ORL} contains an error in the choice of dual solution;
it is repaired in \cite[Remark 2.9]{XFLPsiam}, and the factor $r^2(1+\epsilon)^2$ stands.
The different powers of $(1+\epsilon)$ are genuine: in the symmetric case, a principal interchange that changes $\lvert\det A[S,S]\rvert$ by
at most a factor $1+\epsilon$ bounds the corresponding non-principal $\lvert\det A[S,T]\rvert$ (one row of $S$ replaced) by a factor $\sqrt{1+\epsilon}$
(see \cite[Lemma 2.4]{XFLPsiam}); the dual-feasibility argument then incurs this factor twice, giving $(\sqrt{1+\epsilon})^2=1+\epsilon$.
In the general case, an interchange of a single row or column is bounded only by $1+\epsilon$, and the factor is incurred twice.

Theorems~\ref{thm:approx} and~\ref{thm:symapprox} yield the following approximation algorithms (see
\cite{FampaLee2018ORL,XFLPsiam}). Starting from any nonsingular $r\times r$ submatrix $A[S,T]$ (resp., principal submatrix $A[S,S]$),
repeatedly replace one row index in $S$ or one column index in $T$ (resp., one index in $S$, as a row and as a column) by another, as
long as some such interchange increases the absolute determinant by a factor greater than $1+\epsilon$; then construct $H$ from the final
submatrix by Theorem~\ref{rbyrsol} (resp., Theorem~\ref{thm:symconstruction}). If $A$ is rational and $\epsilon>0$ is
fixed, a $(1+\epsilon)$-local maximizer can be found this way in polynomial time (see \cite[Thm.~10]{FampaLee2018ORL} and
\cite[Thm.~2.8]{XFLPsiam}). These algorithms thus \emph{locally} maximize $\lvert\det(A[S,T])\rvert$
or $\lvert\det(A[S,S])\rvert$ via simple interchanges, i.e., they are local-search heuristics for \ref{MADP} and \ref{MADP-sym} with
$C:=A$ and $s:=r$.
It is natural to ask whether seeking a \emph{global} maximizer has any theoretical or empirical benefit.
Of course, a global maximizer satisfies the hypotheses of Theorems~\ref{thm:approx} and~\ref{thm:symapprox}
with $\epsilon=0$, so the guarantee does not get worse; the question is whether the actual 1-norm (and number of nonzeros) of $H$ improves in practice.
In the next section we show that, because $s=r$ here, these problems reduce to \ref{MESP}, which makes the question computationally tractable for moderate sizes.


\section{The case \texorpdfstring{$s=\rank(C)$}{s = rank(C)}: reduction to MESP}\label{sec:s=r}

\begin{theorem}\label{thm:sr}
Let $C\in\mathbb{R}^{m\times n}$ have rank $r$, and write $C=FG^\top$ with $F\in\mathbb{R}^{m\times r}$ and
$G\in\mathbb{R}^{n\times r}$ (e.g., from a compact SVD or a rank-revealing factorization). Then for all $S\subseteq M$, $T\subseteq N$
with $|S|=|T|=r$,
\[
\log\lvert\det C[S,T]\rvert  = {\textstyle\frac12}\ldet\big((FF^\top)[S,S]\big) + {\textstyle\frac12}\ldet\big((GG^\top)[T,T]\big).
\]
Hence \ref{MADP} with $s=r$ decomposes into two independent instances of \ref{MESP}, with the rank-$r$ positive-semidefinite
matrices $FF^\top$ and $GG^\top$, and $s=r$.
If moreover $C$ is symmetric, with $C=Q\Lambda Q^\top$, $Q\in\mathbb{R}^{n\times r}$, $\Lambda\in\mathbb{R}^{r\times r}$
nonsingular (e.g., from a compact eigendecomposition), then for $|S|=r$,
\[
\log\lvert\det C[S,S]\rvert  = \log\lvert\det\Lambda\rvert  + \ldet\big((QQ^\top)[S,S]\big),
\]
so \ref{MADP-sym} with $s=r$ is an instance of \ref{MESP} with the rank-$r$ positive-semidefinite matrix $QQ^\top$.
\end{theorem}
\begin{proof}
$C[S,T]=F[S,\cdot]\,G[T,\cdot]^\top$ is a product of two $r\times r$ matrices, so
$\lvert\det C[S,T]\rvert=\lvert\det F[S,\cdot]\rvert\,\lvert\det G[T,\cdot]\rvert$, and $(\det F[S,\cdot])^2=\det\big((FF^\top)[S,S]\big)$; similarly for $G$.
The symmetric case is identical with $C[S,S]=Q[S,\cdot]\,\Lambda\,Q[S,\cdot]^\top$.
\end{proof}

\begin{remark}\label{rem:linxfactor}
The factorization in Theorem~\ref{thm:sr} is not unique, but the choice is immaterial for optimization: replacing $F$ by $FW$ with $W$ nonsingular
changes $\ldet((FF^\top)[S,S])$ by the constant $2\log\lvert\det W\rvert$. Choosing $F$ (and $G$, $Q$) with orthonormal columns makes
$FF^\top$ the orthogonal projector onto the column space of $C$, and the resulting \ref{MESP} instances depend only on the
column and row spaces of $C$.
\end{remark}

\begin{remark}\label{rem:linxlimit}
For $s=r$, the least value of the \ref{linx} bound for $FF^\top$ over $\gamma>0$ is attained in the limit $\gamma\to\infty$, and this
limit shifts by $2\log\lvert\det W\rvert$ when $F$ is replaced by $FW$, just as the \ref{MESP} objective does (Remark~\ref{rem:linxfactor}).
In detail, let
$f_\gamma(x):=\frac12\big(\ldet(\gamma FF^\top\Diag(x)FF^\top+\Diag(\e-x))-s\log\gamma\big)$ denote the \ref{linx} objective.
\begin{enumerate}
\item[(i)] For each $x\in[0,1)^m$, $f_\gamma(x)$ is nonincreasing in $\gamma$. Indeed, let $A:=FF^\top\Diag(x)FF^\top$, which is positive semidefinite
of rank at most $r=s$, and $D:=\Diag(\e-x)\succ0$. Then $\gamma\frac{d}{d\gamma}\,2f_\gamma(x)=\Trace\big((\gamma A+D)^{-1}\gamma A\big)-s$, and
$(\gamma A+D)^{-1}\gamma A$ is similar to $Y(I+Y)^{-1}$ with $Y:=\gamma D^{-1/2}AD^{-1/2}\succeq0$, so its eigenvalues lie in $[0,1)$ and at most
$s$ of them are nonzero; hence the derivative is negative. So the \ref{linx} bound is nonincreasing in $\gamma$, and its best value is its
limit as $\gamma\to\infty$.
\item[(ii)] With $K:=F^\top\Diag(x)F$, the matrix-determinant lemma gives $\det(\gamma FKF^\top+D)=\det(D)\det(I_r+\gamma KF^\top D^{-1}F)$.
Hence, if $K$ is nonsingular, then as $\gamma\to\infty$,
\[
f_\gamma(x)\;\longrightarrow\;{\textstyle\frac12}\Big(\textstyle\sum_{i}\log(1-x_i)+\ldet\big(F^\top\Diag(x)F\big)+\ldet\big(F^\top\Diag(\e-x)^{-1}F\big)\Big).
\]
\item[(iii)] Replacing $F$ by $FW$ adds $2\log\lvert\det W\rvert$ to each of the two $\ldet$ terms in (ii), and hence $2\log\lvert\det W\rvert$ to
the limit: exactly the shift of the \ref{MESP} objective.
\end{enumerate}
Because $f_\gamma$ decreases to its limit as $\gamma\to\infty$, the limit and the maximum over $x$ can be exchanged; so the optimized \ref{linx}
bound for $FF^\top$, minus the optimal value of \ref{MESP} for $FF^\top$, is the same for every choice of factor.
\end{remark}

Given a matrix $A\in\mathbb{R}^{n\times p}$ of full column rank $p$ and an integer $s$ satisfying $p\leq s \leq n$, the \emph{pure 0/1 D-Opt} problem is

\begin{equation}\tag{\textup{0/1 D-Opt}}\label{DOPT}
\max \left\{\ldet (A[S,\cdot]^\top A[S,\cdot])  ~:~ S\subseteq N,~ |S|=s\right\}.
\end{equation}
The problem is a central one in regression design; see \cite{PonteFampaLeeMPB} and the many references therein. One of the best upper bounds for \ref{DOPT} is the \emph{natural bound}
\begin{equation}\tag{\textup{$\mathcal{N}$}}\label{Natural}
\max \left\{\ldet (A^\top\Diag(x)A)  ~:~ \e^\top x = s,~ x\in [0,1]^n\right\}.
\end{equation}

\begin{remark}\label{rem:dopt}
For $s=r$, the \ref{MESP} instances of Theorem~\ref{thm:sr} are pure 0/1 D-Opt instances: for $|S|=r$ we have
$\ldet\big((FF^\top)[S,S]\big)=\ldet\big(F[S,\cdot]^\top F[S,\cdot]\big)$, so \ref{MESP} with $C:=FF^\top$ and $s=r$ is 
precisely \ref{DOPT} with $A:=F$.
Equivalently, by the map $\mathcal{M}$ of \cite{MESP2DOPT}, it is \ref{MESP} with $s=m-r$ on the complementary projector
$I_m-UU^\top$, where $U$ is an orthonormal basis of the column space of $C$. Covariance matrices of this type (singular, with all
positive eigenvalues equal) are exactly the class for which \cite{MESP2DOPT} observed that the usual ranking of \ref{MESP} bounds is
reversed: \ref{linx} is among the weakest, while the natural bound for 0/1 D-Opt is one of the strongest. Our small tests are consistent with this: the natural bound (with $A:=F$ and $s:=r$) was tighter than the optimized
\ref{linx} bound on every instance that we tried. For $s=r$, we therefore do not pursue \ref{linx}; global optima can be computed with the
B\&B for 0/1 D-Opt of \cite{PonteFampaLeeMPB}, and we refer to \cite{MESP2DOPT} for a thorough comparison of the available bounds
for this class.
\end{remark}

\subsection*{Consequences}
\noindent\emph{Complexity.}
The reduction to \ref{MESP} does not make the case $s=r$ easy. For a $d\times n$ matrix $A$, the problem of finding a maximum
absolute $d\times d$ subdeterminant of $A$ is NP-hard, and there is a constant $c>1$ such that it cannot be approximated within a factor
of $c^d$ in polynomial time unless $\mathrm{P}=\mathrm{NP}$ (see \cite{DiSumma2015}).

\begin{proposition}\label{prop:hard}
There is a constant $c>1$ such that, unless $\mathrm{P}=\mathrm{NP}$, none of the following can be approximated within a factor of $c^s$
(in the absolute determinant) in polynomial time: \ref{MADP}, even when $s=m=\rank(C)$; \ref{MADP-sym}; and \ref{MESP}, even when
$s=\rank(C)$. In particular, all three are NP-hard in the case $s=\rank(C)$.
\end{proposition}
\begin{proof}
Let $A\in\mathbb{Q}^{d\times n}$ have rank $d$. Then the maximum absolute $d\times d$ subdeterminant of $A$ is \ref{MADP} for $C:=A$
with $s=m=d$. Moreover, $C':=A^\top A$ is positive semidefinite, rational, of rank $d$, and computable in polynomial time, and for
$|T|=d$ we have $\det C'[T,T]=(\det A[\cdot,T])^2$; so \ref{MESP} for $C'$ with $s=d$, which is also an instance of \ref{MADP-sym}, has
optimal value $2\log$ of the maximum absolute $d\times d$ subdeterminant of $A$. An approximation within $c^s$ for either problem
therefore gives an approximation within $c^d$ (resp., $c^{d/2}$) of the latter.
\end{proof}

This complements the hardness result of \cite[Cor.~12]{MESP2DOPT} for \ref{MESP} with singular $C$ whose positive eigenvalues
are all equal (and arbitrary $s$).

\medskip

\noindent\emph{Local search.}
In the local search of Theorem~\ref{thm:approx}, a row interchange changes only $\lvert\det F[S,\cdot]\rvert$ and a column
interchange changes only $\lvert\det G[T,\cdot]\rvert$. Concretely, in the implementations of \cite{FLPXjogo}, the improvement factor
of a candidate row (resp., column) interchange is computed by Cramer's rule from $A[S,T]$, and it equals the corresponding
ratio $\lvert\det F[S',\cdot]\rvert /\lvert\det F[S,\cdot]\rvert$ (resp., $\lvert\det G[T',\cdot]\rvert /\lvert\det G[T,\cdot]\rvert$), which does not depend on the current
column (resp., row) set. Hence each row move made by any of the determinant-based searches 
of \cite{FLPXjogo} is exactly the move that the same rule would make in a \ref{MESP} local search on $FF^\top$ alone, and
likewise for columns and $GG^\top$. The interleaving of row and column moves (the only difference from running the two searches one after the
other) therefore has no effect at all: from a given starting pair $(S_0\,,T_0)$,
the output is $(S^*,T^*)$, where $S^*$ and $T^*$ are the outputs of the two \ref{MESP} local searches started from $S_0$ and $T_0\,$.
Likewise, the determinant-based searches for the symmetric case in \cite{FLPXjogo}, which use principal interchanges,
are \ref{MESP} local searches on $QQ^\top$; and the searches for the ah-symmetric case, which fix a set $S$ of $r$ linearly
independent rows and interchange only columns, are \ref{MESP} local searches on $GG^\top$.

\medskip
\noindent\emph{Global optimization.}
Global optima for \ref{MADP} and \ref{MADP-sym} with $s=r$ can be computed with existing \ref{MESP} B\&B methods
(see \cite{FLbook}), applied to $FF^\top$ and $GG^\top$ (or $QQ^\top$), using any bound valid for positive-semidefinite
data of rank $s$. Note that these instances are extreme in the sense that $s$ equals the rank of the covariance matrix,
i.e., they are maximum-volume row-subset problems for a tall $m\times r$ matrix (see \cite{CivrilMagdon2009}); how the various
\ref{MESP} bounds behave in this regime is itself of interest (see Remark~\ref{rem:dopt} and Experiment~2 in Section~\ref{sec:experiments}). 

\medskip
\noindent\emph{The ah-symmetric case.}
The local searches of \cite{XFLPsiam,FLPXjogo} for ah-symmetric generalized inverses first fix an arbitrary set of $r$
linearly independent rows, and then search over column sets. By Theorem~\ref{thm:sr}, with the rows fixed this is a single
\ref{MESP} instance on $GG^\top$; see Section~\ref{sec:outlook}.


\section{General \texorpdfstring{$s\le\rank(C)$}{s <= rank(C)}: bounds and B\&B}\label{sec:general}

When $s<\rank(C)$, the factorization argument of Theorem~\ref{thm:sr} fails ($C[S,T]$ is a product of an $s\times r$ and an
$r\times s$ matrix), and we no longer have a reduction of \ref{MADP} or \ref{MADP-sym} to \ref{MESP}. We first record a simple baseline bound; then we show that the linx bound extends to both problems, give a reduction to \ref{MESP}
bounds via the Cauchy--Binet formula, and combine these bounds in a B\&B algorithm.

\subsection{A baseline: the singular-value bound}\label{sec:sv}

\begin{proposition}\label{prop:sv}
Let $C\in\mathbb{R}^{m\times n}$. For all $S\subseteq M$, $T\subseteq N$ with $|S|=|T|=s$, we have $\sigma_i(C[S,T])\le\sigma_i(C)$ for $i=1,\ldots,s$, and hence
\[
\log\lvert\det C[S,T]\rvert  \le \sum_{i=1}^s \log\sigma_i(C).
\]
In particular, for symmetric $C$ with eigenvalues ordered so that $|\lambda_1(C)|\ge|\lambda_2(C)|\ge\cdots$, the optimal value
of \ref{MADP-sym} is at most $\sum_{i=1}^s\log\lvert \lambda_i(C)\rvert$.
\end{proposition}
\begin{proof}
$C[S,T]=I[\cdot,S]^\top\, C\, I[\cdot,T]\,$, and multiplying by matrices of operator norm at most $1$ does not increase any
singular value (see, e.g., \cite{Thompson1972} for the sharper interlacing inequalities). Then
$\lvert\det C[S,T]\rvert=\prod_{i=1}^s\sigma_i(C[S,T])$. For symmetric $C$, the singular values are the $|\lambda_i(C)|$.
\end{proof}

For positive-semidefinite $C$ and $S=T$, the bound in Proposition~\ref{prop:sv} is the spectral bound for \ref{MESP} (see \cite{FLbook}). It is cheap but,
as we will see, weak; it serves as a baseline for the linx-type bounds below.

\subsection{A key identity}\label{sec:identity}

The linx-type bounds of Sections~\ref{sec:MADP-sym} and~\ref{sec:MADP} rest on the following elementary identity.

\begin{lemma}\label{lem:key}
Let $C\in\mathbb{R}^{m\times n}$, $\hat x\in\{0,1\}^m$ and $\hat y\in\{0,1\}^n$ with $\e^\top\hat x=\e^\top\hat y=s$,
and let $S:=\mathcal{S}(\hat x)$, $T:=\mathcal{S}(\hat y)$. Then, for every $\gamma>0$,
\[
\det\left(\gamma\, C\Diag(\hat y)C^\top + \Diag(\e-\hat x)\right) = \gamma^s\left(\det C[S,T]\right)^2 .
\]
\end{lemma}
\begin{proof}
Let $\bar S:=M\setminus S$, and define the square $m\times m$ matrix
$L:=\left(\sqrt{\gamma}\,C[\cdot,T] ~~ I[\cdot,\bar S]\right)$
(it is square because $|T|+|\bar S|=s+(m-s)=m$). Then
\[
LL^\top = \gamma\, C[\cdot,T]C[\cdot,T]^\top + I[\cdot,\bar S]I[\cdot,\bar S]^\top
= \gamma\, C\Diag(\hat y)C^\top + \Diag(\e-\hat x).
\]
Ordering the rows of $L$ as $(S,\bar S)$, we get the block lower-triangular matrix
\[
\begin{pmatrix} \sqrt{\gamma}\,C[S,T] & 0\\ \sqrt{\gamma}\,C[\bar S,T] & I\end{pmatrix},
\]
so $\det L = \pm\gamma^{s/2}\det C[S,T]$, and $\det(LL^\top)=(\det L)^2=\gamma^s(\det C[S,T])^2$.
\end{proof}

Note that Lemma~\ref{lem:key} needs no assumption on $C$ (no symmetry, no definiteness, and no nonsingularity of $C[S,T]$).
Also note that the function
\[
(x,y)\mapsto \ldet\left(\gamma\, C\Diag(y)C^\top + \Diag(\e-x)\right)
\]
is concave on $[0,1]^m\times[0,1]^n$, again with no assumption on $C$: the matrix is affine in $(x,y)$ and positive semidefinite
there, and $\ldet$ is concave on the positive-semidefinite matrices, as an extended-real-valued function that takes the value $-\infty$ at
singular matrices. The function is finite wherever the matrix is positive definite, in particular whenever $x<\e$, but it can be
$-\infty$ elsewhere (e.g., at a binary point with $C[S,T]$ singular). It is also upper semicontinuous, so its maximum over a compact convex
set is attained; and in the relaxations below this maximum is finite, because there is a binary feasible point with $C[S,T]$ nonsingular
(for \ref{MADP} because $s\le\rank(C)$, and for \ref{MADP-sym} by our assumption in Section~\ref{sec:intro}), at which the value is finite
by Lemma~\ref{lem:key}.


\subsection{The linx bound for \texorpdfstring{\protect{\rm\ref{MADP-sym}}}{MADP-sym}}\label{sec:MADP-sym}

Specializing Lemma~\ref{lem:key} to $m=n$ and $\hat x=\hat y$, we recover the identity underlying the linx bound.

\begin{theorem}\label{thm:sym}
For any $C\in\mathbb{R}^{n\times n}$ (in particular, any symmetric $C$), any $\hat x \in \{0,1\}^n$ with $\e^\top\hat x=s$,
and any $\gamma>0$,
\[
\log\lvert\det C[\mathcal{S}(\hat x), \mathcal{S}(\hat x)]\rvert
= {\textstyle\frac{1}{2}}\left(\ldet\left(\gamma\,C\Diag(\hat x)C^\top + \Diag(\e-\hat x)\right) - s\log\gamma\right).
\]
\end{theorem}
With $\gamma=1$, this is \cite[Lemma 1]{Kurt_linx}, the identity on which \ref{linx} is based. It is stated there in the setting of
\ref{MESP} (so $C$ positive semidefinite), and its proof, via the Schur determinant formula, uses that $C[S,S]$ is nonsingular but not
that $C$ is positive semidefinite. The proof via Lemma~\ref{lem:key} requires neither, and it extends to principal submatrices of
nonsymmetric square $C$ (with $C\Diag(x)C$ replaced by $C\Diag(x)C^\top$).
Similarly, the proof of \cite[Lemma 2]{Kurt_linx}, that the \ref{linx} bound is the same for an instance and its complementary
instance (with $C^{-1}$ and $n-s$), uses only that $C$ is symmetric and nonsingular; so for nonsingular indefinite $C$, complementation
(which is valid for \ref{MADP-sym} by Jacobi's identity) gives nothing new for \ref{linx}.
Consequently:

\begin{corollary}\label{cor:linxsym}
For symmetric $C$ and any $\gamma>0$, the \ref{linx} bound is a valid upper bound for \ref{MADP-sym}.
\end{corollary}

We emphasize that the linx objective is concave without any assumption on the definiteness of $C$.
With this bound we can build a B\&B algorithm for \ref{MADP-sym} much as for \ref{MESP} (see \cite{Kurt_linx,FLbook}), using
(i) lower bounds from the usual heuristics (greedy, local search, rounding of relaxation solutions), and (ii) variable fixing
based on dual information from the \ref{linx} relaxation, whose derivation in \cite{Kurt_linx} does not use positive
semidefiniteness of $C$. The one point needing care is branching. Fixing $x_j=0$ simply deletes row and column $j$ of $C$.
For \ref{MESP}, fixing $x_j=1$ is carried out by passing to the Schur complement $C/C_{jj}\,$, with $s-1$ in place of $s$ and the
constant $\log C_{jj}$ added; for \ref{MADP-sym} the same works, with $\log\lvert C_{jj}\rvert$, provided $C_{jj}\neq0$. For indefinite $C$
we may have $C_{jj}=0$ (which is common for sparse $C$), and then the Schur step is unavailable. An alternative that is always valid
(by Lemma~\ref{lem:key}, applied at binary points) is to keep $x_j$ in the relaxation with the constraint $x_j=1$. But this is weaker:
in small tests with random symmetric indefinite $C$ ($n=9$, $s=4$), the bound after the Schur reduction was smaller on every
instance, by about $0.06$--$0.2$. A similar phenomenon, that reducing a subproblem before bounding is better than bounding with the
fixed variable retained, was established in \cite[Thm.~40]{MESP2DOPT} for B\&B with bounds transferred between \ref{MESP} and 0/1 D-Opt.
We therefore use the following rule. Let $\mathcal{F}$ be the set of indices fixed to $1$ at a node. We choose $\mathcal{F}'\subseteq\mathcal{F}$, as large as possible,
with $C[\mathcal{F}',\mathcal{F}']$ nonsingular; we pass to the Schur complement of $C[\mathcal{F}',\mathcal{F}']$ (on the indices not fixed to $0$),
with $s-|\mathcal{F}'|$ in place of $s$ and the constant $\log\lvert\det C[\mathcal{F}',\mathcal{F}']\rvert$ added; and we keep the indices of
$\mathcal{F}\setminus\mathcal{F}'$ in the relaxation as variables fixed to $1$.
When all relevant diagonal entries are nonzero, this is the usual one-at-a-time Schur step; when $C_{jj}=0$, index $j$ waits until
a later index $k$ with $C[\{j,k\},\{j,k\}]$ nonsingular is fixed to $1$, at which point the $2\times2$ block is eliminated.
For numerical stability, branching can also favor indices $j$ with $|C_{jj}|$ bounded away from $0$.


\subsection{Linx-type bounds for \texorpdfstring{\protect{\rm\ref{MADP}}}{MADP}}\label{sec:MADP}

\subsubsection{Symmetric embedding}
A natural first approach is to embed $C\in\mathbb{R}^{m\times n}$ into the symmetric (indefinite) matrix
\[
B := \begin{pmatrix} 0 & C\\ C^{\top} &0 \end{pmatrix}\in \Real^{(m+n)\times(m+n)}.
\]

\begin{theorem}\label{thm:nonsym}
For $C\in\mathbb{R}^{m\times n}$, $\hat x \in \{0,1\}^m$ and $\hat y \in \{0,1\}^n$ with $\e^\top\hat x=\e^\top\hat y=s$,
and $\hat z:=\binom{\hat x}{\hat y}$,
\[
\left(\det C[\mathcal{S}(\hat x), \mathcal{S}(\hat y)]\right)^4 = \det\left(B\Diag(\hat z)B + I-\Diag(\hat z)\right).
\]
\end{theorem}
\begin{proof}
A direct computation gives the block-diagonal form
\begin{equation}\label{eq:blockdiag}
B\Diag(z)B + I-\Diag(z) =
\begin{pmatrix}
C\Diag(y)C^\top + \Diag(\e-x) & 0\\
0 & C^\top\Diag(x)C + \Diag(\e-y)
\end{pmatrix},
\end{equation}
for all $z=\tbinom{x}{y}$ with $x\in\mathbb{R}^m$ and $y\in\mathbb{R}^n$. Applying Lemma~\ref{lem:key} (with $\gamma=1$) to $C$ for the first block and to $C^\top$ for the second block,
each block has determinant $(\det C[\mathcal{S}(\hat x),\mathcal{S}(\hat y)])^2$.
\end{proof}

Theorem~\ref{thm:nonsym} yields a bound allowing a separate scale factor for each block: for $\gamma_1\,,\gamma_2>0$, let $\Gamma$ be the diagonal matrix of order
$m+n$ whose first $m$ diagonal entries are $\sqrt{\gamma_1}$ and whose last $n$ diagonal entries are $\sqrt{\gamma_2}$. Then an upper bound for \ref{MADP} is given by
\begin{equation}\label{eq:Mbound}
\begin{split}
{\textstyle\frac{1}{4}} \max \Big\{ &\ldet\left(\Gamma B\Diag(z)B\,\Gamma + I-\Diag(z)\right) - s\log\gamma_1-s\log\gamma_2 ~:~\\
&z=\tbinom{x}{y},~\e^\top x=s,~\e^\top y=s,~ z\in[0,1]^{m+n}\Big\}
\end{split}
\end{equation}
Indeed, by \eqref{eq:blockdiag}, the matrix $\Gamma B\Diag(z)B\,\Gamma+I-\Diag(z)$ is block diagonal,
with blocks $\gamma_1C\Diag(y)C^\top+\Diag(\e-x)$ and $\gamma_2C^\top\Diag(x)C+\Diag(\e-y)$, and Lemma~\ref{lem:key} applies to each
block. With
$\gamma_1=\gamma_2=\gamma$, this is a scaled linx bound for a side-constrained instance of \ref{MADP-sym} with the indefinite matrix $B$.

\subsubsection{Row and column linx bounds}
Identity \eqref{eq:blockdiag} shows that the symmetric embedding is not really needed: the objective of \eqref{eq:Mbound}
splits into two pieces, each of which alone gives a valid bound. For $\gamma>0$, $x\in[0,1]^m$ and $y\in[0,1]^n$, define
\begin{align*}
R_\gamma(x,y) &:= {\textstyle\frac12}\left(\ldet\left(\gamma\, C\Diag(y)C^\top + \Diag(\e-x)\right) - s\log\gamma\right),\\
K_\gamma(x,y) &:= {\textstyle\frac12}\left(\ldet\left(\gamma\, C^\top\Diag(x)C + \Diag(\e-y)\right) - s\log\gamma\right),
\end{align*}
(an $m\times m$ and an $n\times n$ determinant, respectively), and let
$P:=\{(x,y)\in[0,1]^m\times[0,1]^n ~:~ \e^\top x=\e^\top y = s\}$.
Note that each of $R_\gamma$ and $K_\gamma$ depends on \emph{both} $x$ and $y$: in $R_\gamma\,$, the column variables $y$ enter through
$C\Diag(y)C^\top$ and the row variables $x$ through $\Diag(\e-x)$, and in $K_\gamma$ the roles are reversed. This coupling is essential
for what follows: because $R_\gamma$ and $K_\gamma$ are maximized over the same set $P$, generally at different points, a convex combination
of them can have a smaller maximum than either one. If instead each depended on only one of $x$ and $y$, the maximum of a convex
combination would be the same convex combination of the maxima, and nothing could be gained over the better of the two.

\begin{theorem}\label{thm:family}
Let $\gamma_1\,,\gamma_2>0$, and for $\alpha\in[0,1]$ let
\[
z(\alpha) := \max\left\{\alpha R_{\gamma_1}(x,y) + (1-\alpha) K_{\gamma_2}(x,y) ~:~ (x,y)\in P\right\}.
\]
Then:
\begin{enumerate}
\item[(a)] $z(\alpha)$ is the optimal value of a convex-optimization problem, and is an upper bound on \ref{MADP} for every $\alpha\in[0,1]$;
\item[(b)] $z(\frac12)$ equals the bound \eqref{eq:Mbound} (with the same $\gamma_1$ and $\gamma_2$);
\item[(c)] $z$ is convex on $[0,1]$; in particular $z(\frac12)\le\frac12\big(z(0)+z(1)\big)$, so the bound
\eqref{eq:Mbound} is never worse than the average of the column bound $z(0)$ and the row bound $z(1)$, and the best bound in the family,
which we call the \emph{optimal mixing bound} and denote by $z(\alpha^*)$, can be found by a one-dimensional convex search over $\alpha$
(in Section~\ref{sec:experiments} we also optimize over $\gamma_1$ and $\gamma_2$).
\end{enumerate}
\end{theorem}
\begin{proof}
(a) Concavity is as noted after Lemma~\ref{lem:key}. For binary $(\hat x,\hat y)\in P$, Lemma~\ref{lem:key} applied to $C$
and to $C^\top$ gives $R_{\gamma_1}(\hat x,\hat y)=K_{\gamma_2}(\hat x,\hat y)=\log\lvert\det C[\mathcal{S}(\hat x),\mathcal{S}(\hat y)]\rvert$,
so every convex combination equals the MADP objective at binary points, and maximizing over $P\supseteq$ (binary points of $P$) gives an upper bound.
(b) The $\ldet$ of the block-diagonal matrix in \eqref{eq:Mbound} is the sum of the $\ldet$'s of its two blocks; subtract
$s\log\gamma_1+s\log\gamma_2$ and divide by $4$ to get $\frac12R_{\gamma_1}+\frac12K_{\gamma_2}\,$.
(c) $z$ is a pointwise maximum of functions affine in $\alpha$.
\end{proof}

\begin{remark}\label{rem:mixing}
The family of Theorem~\ref{thm:family} is an instance of the ``mixing'' of convex-optimization bounds of \cite{Mixing}: $R_{\gamma_1}$
and $K_{\gamma_2}$ are two concave relaxations in the same variables $(x,y)$, each exact at binary points, and $z(\alpha)$ is their
mixing with weights $(\alpha,1-\alpha)$; part~(c) is \cite[Prop.~1]{Mixing}. Two further consequences of \cite{Mixing} apply
verbatim. First, if $(x^*,y^*)$ is optimal for $z(\alpha)$, then $R_{\gamma_1}(x^*,y^*)-K_{\gamma_2}(x^*,y^*)$ is a subgradient of $z$
at $\alpha$ (see \cite[Prop.~2]{Mixing}), so the best $\alpha$ can be found by bisection on its sign. Second, the proof of
\cite[Thm.~18]{Mixing}, that the \ref{linx} bound is convex in $\log\gamma$, uses only the form $\gamma\,C\Diag(x)C+\Diag(\e-x)$ and not
positive semidefiniteness; it applies to $R_\gamma$ and $K_\gamma\,$, so that for fixed $\alpha$, $z$ is jointly convex in
$(\log\gamma_1\,,\log\gamma_2)$, and the scaling searches are convex. Finally, \cite{Mixing} does not mix \ref{linx} with its
complementary bound because the two coincide up to the change $\gamma\mapsto1/\gamma$, in line with the discussion of complementation
in Section~\ref{sec:MADP-sym}; the row and column bounds that we mix here are genuinely different.
\end{remark}

\begin{remark}
Computationally, $R$ involves an $m\times m$ matrix and $K$ an $n\times n$ matrix, versus $(m+n)\times(m+n)$ for \eqref{eq:Mbound}.
When $m$ and $n$ are very different, the cheaper endpoint may be attractive even if it is somewhat weaker.
In the experiments of Section~\ref{sec:experiments}, we optimize over $\alpha$, $\gamma_1$ and $\gamma_2\,$, and we write $z(\alpha^*)$ for the
result; it improved on $\min\{z(0),z(1)\}$ in nearly all instances, though modestly.
\end{remark}

These bounds are used, together with those of the next subsection, in the B\&B of Section~\ref{sec:bb}.

\begin{remark}
For $s=r$, two kinds of bounds are now available for \ref{MADP}: those of Theorem~\ref{thm:family} applied to $C$, and
\ref{MESP} bounds applied to $FF^\top$ and $GG^\top$ via Theorem~\ref{thm:sr}. Neither family obviously dominates the other;
we compare them in Section~\ref{sec:experiments}.
\end{remark}

\subsection{A reduction to \texorpdfstring{\protect{\rm\ref{MESP}}}{MESP} bounds via Cauchy--Binet}\label{sec:cb}

Theorem~\ref{thm:sr} turns \ref{MADP} with $s=\rank(C)$ into \ref{MESP}. For $s<\rank(C)$ there is no such equivalence, but there is an
inequality, which lets us use \emph{any} \ref{MESP} upper bound for \ref{MADP} and \ref{MADP-sym} with $s\le\rank(C)$.

\begin{theorem}\label{thm:cb}
Let $C=FG^\top$ with $F\in\mathbb{R}^{m\times p}$ and $G\in\mathbb{R}^{n\times p}$. Then for all $S\subseteq M$, $T\subseteq N$
with $|S|=|T|=s\le p$,
\[
\log\lvert\det C[S,T]\rvert  \;\le\; {\textstyle\frac12}\ldet\big((FF^\top)[S,S]\big) + {\textstyle\frac12}\ldet\big((GG^\top)[T,T]\big),
\]
with equality when $s=p$.
\end{theorem}
\begin{proof}
By the Cauchy--Binet formula, $\det C[S,T]=\det\big(F[S,\cdot]\,G[T,\cdot]^\top\big)=\sum_{J}\det F[S,J]\,\det G[T,J]$, where the sum
is over $J\subseteq\{1,\ldots,p\}$ with $|J|=s$. By the Cauchy--Schwarz inequality and Cauchy--Binet again,
\[
(\det C[S,T])^2\le\Big(\sum_J(\det F[S,J])^2\Big)\Big(\sum_J(\det G[T,J])^2\Big)=\det\big((FF^\top)[S,S]\big)\det\big((GG^\top)[T,T]\big).
\]
When $s=p$ the sum has a single term.
\end{proof}

For $s=p=\rank(C)$, this is Theorem~\ref{thm:sr}. For $s<\rank(C)$ the right-hand side depends on the factorization, and there is a
canonical, factorization-free choice: with the compact SVD $C=U\Sigma V^\top$, take $F:=U\Sigma^{1/2}$ and $G:=V\Sigma^{1/2}$, which
we call the \emph{balanced factorization} of $C$; then $FF^\top=(CC^\top)^{1/2}$ and $GG^\top=(C^\top C)^{1/2}$. For symmetric $C=Q\Lambda Q^\top$ (compact eigendecomposition), take
$F:=Q|\Lambda|^{1/2}$ and $G:=Q|\Lambda|^{1/2}\operatorname{sign}(\Lambda)$, so that $FF^\top=GG^\top=|C|:=(C^2)^{1/2}$, the matrix absolute
value. Writing $z_{\rm MESP}(Y,s)$ for the optimal value of \ref{MESP} with positive-semidefinite $Y$, we obtain:

\begin{corollary}\label{cor:cb}
For $C\in\mathbb{R}^{m\times n}$ and $s\le\rank(C)$, the optimal value of \ref{MADP} is at most
\[
{\textstyle\frac12}\,z_{\rm MESP}\big((CC^\top)^{1/2},s\big)+{\textstyle\frac12}\,z_{\rm MESP}\big((C^\top C)^{1/2},s\big).
\]
For symmetric $C$ and $s\le\rank(C)$, the optimal value of \ref{MADP-sym} is at most $z_{\rm MESP}\big(|C|,s\big)$.
Both inequalities hold with equality when $s=\rank(C)$. Consequently, every upper bound for \ref{MESP} yields an upper bound for
\ref{MADP} and \ref{MADP-sym}.
\end{corollary}
\begin{proof}
The inequalities follow from Theorem~\ref{thm:cb} with the factorizations above. For $s=r:=\rank(C)$, equality holds in
Theorem~\ref{thm:cb} for every $S,T$, so the two sides have the same maximum.
\end{proof}

\begin{corollary}[\cite{CortinovisKressnerMassei2020}]\label{cor:ckm}
If $C$ is symmetric positive semidefinite, then \ref{MADP} and \ref{MADP-sym} (i.e., \ref{MESP}) have the same optimal value; that is,
a maximum-volume $s\times s$ submatrix can be chosen to be principal.
\end{corollary}
\begin{proof}
Here $(CC^\top)^{1/2}=(C^\top C)^{1/2}=|C|=C$, so by Corollary~\ref{cor:cb} the optimal value of \ref{MADP} is at most $z_{\rm MESP}(C,s)$,
and the reverse inequality is trivial.
\end{proof}

Corollary~\ref{cor:cb} makes the whole range of \ref{MESP} bounds available, including those that, as noted in the Introduction, do not
apply directly to indefinite or nonsymmetric data. In our experiments we use the factorization bound (see \cite{Nikolov,FactPaper,FLbook}), which depends only on the positive-semidefinite matrix and not on how it is factored.

For $s<\rank(C)$, the inequality of Theorem~\ref{thm:cb} is, in general, strict for the balanced factorization. But for each fixed
$(S,T)$ it is tight for a suitable factorization. If $C=FG^\top$ with $p$ columns, then $C=(F\Psi^{1/2})(G\Psi^{-1/2})^\top$ for every
positive-definite $\Psi\in\mathbb{R}^{p\times p}$, and we have the following.

\begin{theorem}\label{thm:exact}
Let $C=FG^\top$ with $F\in\mathbb{R}^{m\times p}$ and $G\in\mathbb{R}^{n\times p}$, and let $S\subseteq M$, $T\subseteq N$ with
$|S|=|T|=s\le p$ and $C[S,T]$ nonsingular. Then
\[
\min_{\Psi\succ0}\left\{{\textstyle\frac12}\ldet\big(F[S,\cdot]\,\Psi\,F[S,\cdot]^\top\big)+{\textstyle\frac12}\ldet\big(G[T,\cdot]\,\Psi^{-1}\,G[T,\cdot]^\top\big)\right\}
=\log\lvert\det C[S,T]\rvert ,
\]
and the minimum is attained at $\Psi:=YY^\top+ZZ^\top$, where $Y:=G[T,\cdot]^\top C[S,T]^{-1}$ and the columns of $Z$ form an orthonormal basis
of the null space of $F[S,\cdot]$.
\end{theorem}
\begin{proof}
Write $\hat F:=F[S,\cdot]$, $\hat G:=G[T,\cdot]$ and $D:=C[S,T]=\hat F\hat G^\top$. By Theorem~\ref{thm:cb}, applied to the factorization
$(F\Psi^{1/2},G\Psi^{-1/2})$, the expression in braces is at least $\log\lvert\det D\rvert$ for every $\Psi\succ0$. For the given $\Psi$, let
$W:=(Y~~Z)\in\mathbb{R}^{p\times p}$. Because $\hat FY=\hat F\hat G^\top D^{-1}=I$ and $\hat FZ=0$, we have $\hat FW=(I~~0)$; as $\hat F$ has
rank $s$ and the columns of $Z$ span its null space, $W$ is nonsingular, so $\Psi=WW^\top\succ0$, and $\hat F$ is the first block row of
$W^{-1}$. Then $\hat F\Psi\hat F^\top=(\hat FW)(\hat FW)^\top=I$. Moreover, $\hat G=D^\top Y^\top$, so if $E$ denotes the second block row of
$W^{-1}$, then $\hat GE^\top=D^\top(EY)^\top=0$; hence $\hat GW^{-\top}=(\hat G\hat F^\top~~\hat GE^\top)=(D^\top~~0)$, and
$\hat G\Psi^{-1}\hat G^\top=(\hat GW^{-\top})(\hat GW^{-\top})^\top=D^\top D$. The expression in braces is
therefore $\frac12\cdot0+\frac12\ldet(D^\top D)=\log\lvert\det D\rvert$.
\end{proof}

Write $\phi_\Psi(S,T)$ for the right-hand side of Theorem~\ref{thm:cb} for the factorization $(F\Psi^{1/2},G\Psi^{-1/2})$. By
Theorem~\ref{thm:exact}, the optimal value of \ref{MADP} is the maximum of $\min_{\Psi\succ0}\phi_\Psi(S,T)$ over the pairs $(S,T)$ with
$|S|=|T|=s$ and $C[S,T]$ nonsingular (there are such pairs because $s\le\rank(C)$), whereas every Cauchy--Binet bound of this type is at
least $\inf_{\Psi\succ0}\max_{|S|=|T|=s}\phi_\Psi(S,T)$. Thus the only loss in the Cauchy--Binet bounds comes from exchanging a minimum
and a maximum. This suggests optimizing over $\Psi$, which we leave for future work.

The opposite, ``one-sided'', choice $(F,G)=(C,I_n)$ in Theorem~\ref{thm:cb} (so $p=n$) gives
$\log\lvert\det C[S,T]\rvert\le\frac12\ldet\big((CC^\top)[S,S]\big)$, which ignores $T$. It is typically much weaker as a bound, but it leads to an
approximation algorithm.

In the next result, as in Proposition~\ref{prop:hard}, we take $C$ rational, so that ``polynomial time'' has its usual meaning in the
bit model: polynomial in the number of bits needed to write down $C$.

\begin{proposition}\label{prop:approx}
For $C\in\mathbb{Q}^{m\times n}$ and $s\le\rank(C)$, one can find, in polynomial time, $S$ and $T$ with $|S|=|T|=s$ and
\[
\lvert\det C[S,T]\rvert\;\ge\;\frac{\max\{\lvert\det C[S',T']\rvert : |S'|=|T'|=s\}}{e^{(s+o(s))/2}\binom{n}{s}^{1/2}}\,.
\]
\end{proposition}
\begin{proof}
Let $(S^*,T^*)$ be optimal. By the one-sided bound, $2\log\lvert\det C[S^*,T^*]\rvert \le z_{\rm MESP}(CC^\top,s)$. Choose $S$ by the
$e^{s+o(s)}$-approximation algorithm for \ref{MESP} of \cite{Nikolov}, applied to $CC^\top$; then
$\det\big((CC^\top)[S,S]\big)\ge e^{-(s+o(s))}(\det C[S^*,T^*])^2$. Let $\bar C:=C[S,\cdot]$. By the Cauchy--Binet formula,
\[
\Phi(\emptyset):=\sum_{|T|=s}(\det \bar C[\cdot,T])^2=\det(\bar C\bar C^\top)=\det\big((CC^\top)[S,S]\big).
\] More generally, for $T_0\subseteq N$ with
$|T_0|=k\le s$, let $\Phi(T_0):=\sum_{T\supseteq T_0\,,\,|T|=s}(\det \bar C[\cdot,T])^2$. Each $T$ with $|T|=s$ containing $T_0$ contains exactly $s-k$ sets
$T_0\cup\{j\}$ with $j\notin T_0\,$, so $\sum_{j\notin T_0}\Phi(T_0\cup\{j\})=(s-k)\,\Phi(T_0)$, and some $j$ has
$\Phi(T_0\cup\{j\})\ge\frac{s-k}{n-k}\Phi(T_0)$. Adding such $j$ one at a time gives $T$ with
$(\det \bar C[\cdot,T])^2=\Phi(T)\ge\Phi(\emptyset)\prod_{k=0}^{s-1}\frac{s-k}{n-k}=\Phi(\emptyset)/\binom{n}{s}$. Each $\Phi(T_0\cup\{j\})$ can be
computed in polynomial time: by Cauchy--Binet, $\det\big(\bar C\Diag(d)\bar C^\top\big)$, with $d_i:=\lambda$ for $i\in T_0\cup\{j\}$ and $d_i:=1$ otherwise,
is a polynomial in $\lambda$ of degree at most $s$, whose coefficient of $\lambda^{k+1}$ is $\Phi(T_0\cup\{j\})$; it can be found by
interpolation. Combining the inequalities gives the claim.
\end{proof}

The factor in Proposition~\ref{prop:approx} is exponential in $s$, which by Proposition~\ref{prop:hard} cannot be avoided entirely; we
state it to show that \ref{MADP} admits a polynomial-time approximation algorithm with an explicit guarantee, not as a practical method.

\subsection{A B\&B algorithm for \texorpdfstring{$s<\rank(C)$}{s < rank(C)}}\label{sec:bb}

The bounds of this section lead to a B\&B algorithm for \ref{MADP} with $s<\rank(C)$. A node is given by sets
$S_{\rm in}\,,S_{\rm out}\subseteq M$ and $T_{\rm in}\,,T_{\rm out}\subseteq N$, and it represents the pairs $(S,T)$ with
$S_{\rm in}\subseteq S\subseteq M\setminus S_{\rm out}$ and $T_{\rm in}\subseteq T\subseteq N\setminus T_{\rm out}\,$. We branch on a single row or
column, fixing it in or out. The main ingredients are as follows.

\medskip
\noindent\emph{Cauchy--Binet bound at a node.} Let $C':=C[M\setminus S_{\rm out}\,,N\setminus T_{\rm out}]$, with its balanced factorization
$C'=F'G'^\top$ (we refactor at every node). By Theorem~\ref{thm:cb}, applied to $C'$, it suffices to bound the maximum of
$\ldet\big((F'F'^\top)[S,S]\big)$ over $S\supseteq S_{\rm in}$ with $|S|=s$, and similarly for $G'$ and $T$. This is \ref{MESP} with the indices
of $S_{\rm in}$ fixed in, which is \ref{MESP} for the Schur complement of $(F'F'^\top)[S_{\rm in}\,,S_{\rm in}]$, with $s-|S_{\rm in}|$ in place of $s$
and the constant $\ldet\big((F'F'^\top)[S_{\rm in}\,,S_{\rm in}]\big)$ added. The Schur complement has the factorization $F'[S',\cdot]\,Z$, where
$S'$ are the free rows and the columns of $Z$ are an orthonormal basis of the null space of $F'[S_{\rm in}\,,\cdot]$; we bound it with the
factorization bound. If $F'[S_{\rm in}\,,\cdot]$ has linearly dependent rows, then $\det C[S,T]=0$ for every $(S,T)$ in the node, which can
therefore be pruned.

\medskip
\noindent\emph{Linx-type bound at a node.} We also use the mixing bound $z(\alpha)$ of Theorem~\ref{thm:family} for $C'$, with
$(\alpha,\gamma_1\,,\gamma_2)$ optimized at the root, imposing $x_i=1$ for $i\in S_{\rm in}$ and $y_j=1$ for $j\in T_{\rm in}$ (which is valid by
Lemma~\ref{lem:key}, applied at binary points). The node bound is the smaller of the two bounds, and never larger than the parent's.

\medskip
\noindent\emph{Variable fixing.} The Cauchy--Binet relaxation is concave, so at a solution $(\bar x,\bar y)$ with supergradient $(g,h)$
the linear function $f(\bar x,\bar y)+g^\top(x-\bar x)+h^\top(y-\bar y)$ bounds its objective on the node. It separates into a row part and a
column part, and maximizing it with $x_i$ (or $y_j$) fixed to $0$ or $1$ is a simple sorting
problem. If the result is no larger than the incumbent value, we fix the variable to the other value. This is the same logic as
the dual-based fixing of \cite{Kurt_linx}, in a form that requires no dual solution.

\medskip
\noindent\emph{Heuristics and numerics.} The initial incumbent is the best of local search started from cross approximation with complete
pivoting (ACA) and from randomized starts. At each node we round the relaxation solution and improve it by local search respecting the
fixings. Bounds are computed by projected (super)gradient ascent with a Frank--Wolfe certificate, so every bound used is valid even when
the ascent is stopped early; children are warm-started from the parent's solution, and a bound that fails numerically is replaced by the
parent's bound.


\section{Numerical experiments}\label{sec:experiments}

\noindent\emph{Setup.}
Experiments~1 and~2 return to the motivating application of Section~\ref{sec:approx}, sparse (symmetric) reflexive generalized inverses,
where $s=r$; Experiments~3--5 concern the case $s<r$. For Experiments~1--3 we generated test instances following the ``small'' design of \cite{FLPXjogo}: for $m=n\in\{50,80,100\}$, $r\in\{0.1n,0.5n\}$ and
density $d\in\{0.25,0.5,1\}$, five general rank-$r$ matrices with singular values $2\theta^{i}$, $i=1,\ldots,r$, where
$\theta=(1/2)^{2/(r+1)}$, and five symmetric rank-$r$ matrices with eigenvalues $\pm 2\theta^i$ (random signs). As in \texttt{sprand} and
\texttt{sprandsym}, sparse instances are obtained by applying random plane rotations to a diagonal matrix until the target density is
reached, and dense instances from random orthonormal factors. All codes are our own Python implementations
(NumPy/SciPy), run on a single core; they and the raw results are available from the authors.

\medskip
\noindent\emph{Experiment 1 (global vs.\ local, $s=r$).}
Here the rank-$r$ matrix $A$ whose sparse reflexive generalized inverse $H$ is sought plays the role of $C$, and $H$ is built from an $r\times r$ (resp., principal)
submatrix $A[S,T]$ by Theorem~\ref{rbyrsol} (resp., Theorem~\ref{thm:symconstruction}). We ask whether replacing a local maximizer of
$\lvert\det A[S,T]\rvert$ by a global one gives a generalized inverse $H$ with smaller 1-norm $\lVert H\rVert_1$ (the quantity that
Theorems~\ref{thm:approx} and~\ref{thm:symapprox} bound) or fewer nonzeros $\lVert H\rVert_0\,$, which counts the entries of absolute value
greater than $10^{-6}$. For each instance we computed the local optimum of the determinant-based search FI$^+$(det) of \cite{FLPXjogo}, started from a
randomized greedy nonsingular submatrix (by Section~\ref{sec:s=r}, run as two independent searches on $F$ and $G$, or one on $Q$). We
then ran a best-first B\&B for the pure 0/1 D-Opt instances of Remark~\ref{rem:dopt}, seeded with the local optimum, using the natural
bound (computed by projected gradient, with a Frank--Wolfe certificate, so that every bound used is valid), variable fixing from the
linear upper bound at the relaxation solution, and rounding plus local search for incumbents, with a limit of $20$ seconds per factor
problem. ``Global'' below means the B\&B incumbent, which is certified optimal where indicated. Table~\ref{tab:exp1} summarizes the
results.

\begin{table}[ht]\centering\small
\caption{Experiment~1: global vs.\ local ($s=r$). Per configuration (5 instances): number of instances where the global solution has strictly larger $\lvert\det\rvert$ (impr.), number certified optimal within the time limit (opt.), mean increase in $\log\lvert\det\rvert$, and mean and minimum ratio $\lVert H_{\rm glob}\rVert_1/\lVert H_{\rm loc}\rVert_1$ and mean ratio of $\lVert \cdot\rVert_0\,$.}\label{tab:exp1}
\begin{tabular}{lrrr|rrrrrr}
case & $n$ & $r$ & $d$ & impr. & opt. & $\Delta\log\lvert\det\rvert$ & $\lVert H\rVert_1$ ratio & min & $\lVert H\rVert_0$ ratio\\\hline
general & 50 & 5 & 0.25 & 0 & 5 & 0.000 & 1.000 & 1.000 & 1.000\\
 & 50 & 5 & 0.50 & 0 & 5 & 0.000 & 1.000 & 1.000 & 1.000\\
 & 50 & 5 & 1.00 & 4 & 5 & 0.168 & 0.954 & 0.881 & 1.000\\
 & 50 & 25 & 0.25 & 0 & 5 & 0.000 & 1.000 & 1.000 & 1.000\\
 & 50 & 25 & 0.50 & 0 & 5 & 0.000 & 1.000 & 1.000 & 1.000\\
 & 50 & 25 & 1.00 & 5 & 0 & 0.599 & 0.918 & 0.842 & 1.000\\
 & 80 & 8 & 0.25 & 1 & 5 & 0.042 & 0.978 & 0.889 & 0.990\\
 & 80 & 8 & 0.50 & 0 & 5 & 0.000 & 1.000 & 1.000 & 1.000\\
 & 80 & 8 & 1.00 & 4 & 3 & 0.164 & 0.940 & 0.712 & 1.000\\
 & 80 & 40 & 0.25 & 1 & 5 & 0.060 & 1.001 & 1.000 & 1.005\\
 & 80 & 40 & 0.50 & 2 & 4 & 0.114 & 0.994 & 0.982 & 1.007\\
 & 80 & 40 & 1.00 & 5 & 0 & 1.138 & 0.927 & 0.880 & 1.000\\
 & 100 & 10 & 0.25 & 0 & 5 & 0.000 & 1.000 & 1.000 & 1.000\\
 & 100 & 10 & 0.50 & 0 & 5 & 0.000 & 1.000 & 1.000 & 1.000\\
 & 100 & 10 & 1.00 & 5 & 0 & 0.501 & 0.914 & 0.790 & 1.000\\
 & 100 & 50 & 0.25 & 2 & 4 & 0.093 & 0.991 & 0.952 & 0.988\\
 & 100 & 50 & 0.50 & 0 & 2 & 0.000 & 1.000 & 1.000 & 1.000\\
 & 100 & 50 & 1.00 & 5 & 0 & 1.586 & 0.916 & 0.822 & 1.000\\
\hline
symmetric & 50 & 5 & 0.25 & 0 & 5 & 0.000 & 1.000 & 1.000 & 1.000\\
 & 50 & 5 & 0.50 & 0 & 5 & 0.000 & 1.000 & 1.000 & 1.000\\
 & 50 & 5 & 1.00 & 0 & 5 & 0.000 & 1.000 & 1.000 & 1.000\\
 & 50 & 25 & 0.25 & 0 & 5 & 0.000 & 1.000 & 1.000 & 1.000\\
 & 50 & 25 & 0.50 & 0 & 5 & 0.000 & 1.000 & 1.000 & 1.000\\
 & 50 & 25 & 1.00 & 5 & 0 & 1.099 & 0.930 & 0.709 & 1.000\\
 & 80 & 8 & 0.25 & 0 & 5 & 0.000 & 1.000 & 1.000 & 1.000\\
 & 80 & 8 & 0.50 & 0 & 5 & 0.000 & 1.000 & 1.000 & 1.000\\
 & 80 & 8 & 1.00 & 4 & 4 & 0.308 & 1.016 & 0.805 & 1.000\\
 & 80 & 40 & 0.25 & 1 & 4 & 0.029 & 0.984 & 0.918 & 1.026\\
 & 80 & 40 & 0.50 & 2 & 4 & 0.200 & 0.992 & 0.930 & 1.001\\
 & 80 & 40 & 1.00 & 5 & 0 & 1.141 & 0.921 & 0.745 & 1.000\\
 & 100 & 10 & 0.25 & 0 & 5 & 0.000 & 1.000 & 1.000 & 1.000\\
 & 100 & 10 & 0.50 & 0 & 5 & 0.000 & 1.000 & 1.000 & 1.000\\
 & 100 & 10 & 1.00 & 4 & 0 & 0.488 & 0.842 & 0.688 & 1.000\\
 & 100 & 50 & 0.25 & 3 & 5 & 0.090 & 0.989 & 0.919 & 1.037\\
 & 100 & 50 & 0.50 & 2 & 4 & 0.229 & 0.950 & 0.870 & 0.970\\
 & 100 & 50 & 1.00 & 5 & 0 & 1.684 & 0.868 & 0.776 & 1.000\\
\end{tabular}
\end{table}

On sparse instances ($d<1$), the local search almost always found the global optimum: in $101$ of the $120$ sparse instances the local optimum was
certified globally optimal, the global solution was better in only $14$, and the improvement in $\log\lvert\det\rvert$ was at most $0.99$. On dense instances, the global solution was better in $28$ of $30$ general and $23$ of $30$ symmetric instances, by up to
$2.6$ in $\log\lvert\det\rvert$ for $r=0.5n$ (where optimality was not certified within the time limit, so the true improvement may be larger).
The effect on the 1-norm of $H$ is mostly but not uniformly favorable: among the $65$ instances where the global solution was better,
$\lVert H\rVert_1$ decreased in $50$ (by up to about $30\%$) and increased in $15$. So, empirically, globally maximizing the absolute
determinant pays off for dense matrices, while for sparse matrices the local search is already (essentially) optimal. The number of
nonzeros of $H$ is essentially unaffected.

\medskip
\noindent\emph{Experiment 2 (bounds for $s=r$).}
For the general instances with $n\in\{50,80\}$ (three per configuration), Table~\ref{tab:exp2} compares, against the best-known value
from Experiment~1, the natural bound for the pure 0/1 D-Opt instances (plus $\sum_{i}\log\sigma_i$), the singular-value bound of
Proposition~\ref{prop:sv}, and the bounds of Theorem~\ref{thm:family} applied to $C$ directly: $z(0)$ and $z(1)$ (each with
optimized scaling), and the optimal mixing bound $z(\alpha^*)$, minimizing over $\alpha$, $\gamma_1$ and $\gamma_2\,$. Following \cite{Mixing}, we computed the latter by alternating
between a bisection on $\alpha$ for fixed scalings (Remark~\ref{rem:mixing}) and a joint convex search over $(\log\gamma_1\,,\log\gamma_2)$
for fixed $\alpha$, starting from $\alpha=\frac12$ and the optimal scalings of $z(1)$ and $z(0)$; because every value computed along the
way is a valid bound, we report the smallest. Two rounds sufficed in all cases. For numerical robustness we scale $C$ so that
$\sigma_s(C)=1$ before the scaling searches.
For $r=0.1n$ the natural bound is much the best, in line with Remark~\ref{rem:dopt}. For $r=0.5n$ the picture is mixed: $z(\alpha^*)$
was smaller than the natural bound on $15$ of the $36$ instances, all of them with $r=0.5n$ (that is, on $15$ of the
$18$ instances with $r=0.5n$). The optimal mixing bound $z(\alpha^*)$ improved on $\min\{z(0),z(1)\}$ on $34$ of the $36$
instances, by $0.075$ on average (at most $0.41$). The singular-value
bound is far weaker than all others. For dense instances with $r=0.5n$, all gaps are large, and we cannot tell how much of this is due to
the bounds and how much to the best-known values.

\begin{table}[ht]\centering\small
\caption{Experiment~2 ($s=r$): mean gap (3 instances) between upper bounds and the best-known value: natural bound for the pure 0/1 D-Opt instances of Remark~\ref{rem:dopt}, singular-value bound, the column bound $z(0)$ and the row bound $z(1)$ (each with optimized scaling), and the optimal mixing bound $z(\alpha^*)$.}\label{tab:exp2}
\begin{tabular}{rrr|rrrrr}
$n$ & $r$ & $d$ & natural & sing.\ val. & $z(0)$ & $z(\alpha^*)$ & $z(1)$\\\hline
50 & 5 & 0.25 & 0.00 & 2.72 & 0.17 & 0.01 & 0.11\\
50 & 5 & 0.50 & 0.00 & 3.48 & 0.31 & 0.11 & 0.29\\
50 & 5 & 1.00 & 0.24 & 8.44 & 2.08 & 1.69 & 1.98\\
50 & 25 & 0.25 & 0.23 & 5.12 & 0.25 & 0.19 & 0.22\\
50 & 25 & 0.50 & 0.29 & 7.11 & 0.37 & 0.27 & 0.40\\
50 & 25 & 1.00 & 4.71 & 21.14 & 4.77 & 4.71 & 4.75\\
80 & 8 & 0.25 & 0.03 & 5.16 & 0.45 & 0.24 & 0.45\\
80 & 8 & 0.50 & 0.02 & 5.34 & 0.53 & 0.30 & 0.40\\
80 & 8 & 1.00 & 0.83 & 15.50 & 4.40 & 3.99 & 4.44\\
80 & 40 & 0.25 & 0.47 & 9.19 & 0.46 & 0.35 & 0.39\\
80 & 40 & 0.50 & 0.54 & 10.98 & 0.41 & 0.35 & 0.62\\
80 & 40 & 1.00 & 10.02 & 36.76 & 10.00 & 9.97 & 10.04\\
\end{tabular}
\end{table}

\medskip
\noindent\emph{Experiment 3 (bounds for $s<r$).}
For two instances each of the general and symmetric matrices with $n=50$, $r=25$ and $d\in\{0.25,0.5,1\}$, and $s\in\{5,10,15,20\}$,
Table~\ref{tab:exp3} reports gaps between upper bounds and the best value found by a local search (row and column interchanges for
\ref{MADP}, principal interchanges for \ref{MADP-sym}) from ten (resp., five) randomized starts. For \ref{MADP}, the optimal mixing bound $z(\alpha^*)$ improved on $\min\{z(0),z(1)\}$ on all $24$ instances, with $\alpha^*$
ranging from $0.13$ to $0.91$; but the improvement was only $0.058$ on average, and at most $0.13$. For both problems, the linx-type bounds are far stronger than the
singular-value bound: on the sparse instances their gaps are typically $0.1$--$1.3$, versus $1$--$6.7$. The bound of
Corollary~\ref{cor:cb}, computed with the factorization bound (C--B in Table~\ref{tab:exp3}), is complementary: it is better on all
dense instances (by about $0.5$--$1.7$ on average) and for \ref{MADP-sym} also for $d=0.5$ and $s\ge15$, but worse on the other sparse
instances; because both are valid, one can use the smaller. On dense instances all gaps remain fairly large, and, as in
Experiment~2, part of the gap is surely due to the lower bounds.

\begin{table}[ht]\centering\small\setlength{\tabcolsep}{4pt}
\caption{Experiment~3 ($n=50$, $r=25$, $s<r$): mean gap (2 instances) between upper bounds and the best value found by multistart local search. ``C--B'' is the bound of Corollary~\ref{cor:cb}, with the factorization bound used for the \ref{MESP} instances.}\label{tab:exp3}
\begin{tabular}{rr|rrrrr|rrr}
&& \multicolumn{5}{c|}{\rm MADP} & \multicolumn{3}{c}{\rm MADP-sym}\\
$d$ & $s$ & sing.\ val. & $z(0)$ & $z(\alpha^*)$ & $z(1)$ & C--B & sing.\ val. & \textup{linx} & C--B\\\hline
0.25 & 5 & 1.45 & 0.32 & 0.23 & 0.26 & 0.57 & 1.19 & 0.09 & 0.23\\
0.25 & 10 & 3.22 & 0.95 & 0.87 & 0.94 & 1.24 & 2.46 & 0.32 & 0.55\\
0.25 & 15 & 3.98 & 0.88 & 0.81 & 0.94 & 1.22 & 3.35 & 0.45 & 0.62\\
0.25 & 20 & 4.53 & 0.61 & 0.55 & 0.72 & 0.90 & 3.99 & 0.61 & 0.70\\
0.50 & 5 & 2.23 & 0.71 & 0.55 & 0.59 & 0.92 & 1.55 & 0.11 & 0.15\\
0.50 & 10 & 4.46 & 1.31 & 1.17 & 1.29 & 1.76 & 3.56 & 0.64 & 0.71\\
0.50 & 15 & 5.83 & 1.34 & 1.24 & 1.49 & 1.71 & 4.59 & 0.65 & 0.52\\
0.50 & 20 & 6.65 & 1.27 & 1.11 & 1.26 & 1.28 & 5.48 & 0.66 & 0.47\\
1.00 & 5 & 6.77 & 3.29 & 3.19 & 3.34 & 2.66 & 6.72 & 3.09 & 2.44\\
1.00 & 10 & 11.74 & 5.08 & 4.96 & 5.10 & 3.96 & 11.98 & 5.15 & 3.90\\
1.00 & 15 & 15.92 & 6.56 & 6.46 & 6.55 & 5.03 & 15.93 & 6.38 & 4.66\\
1.00 & 20 & 18.64 & 6.72 & 6.64 & 6.69 & 5.06 & 19.02 & 6.90 & 5.17\\
\end{tabular}
\end{table}

\medskip
\noindent\emph{Experiment 4 (cross approximation, $s<r$).}
The setting of \cite{GoreinovTyrtyshnikov2001} gives a natural test with a meaningful downstream quantity, because the skeleton
error $\lVert C-C[\cdot,T]\,C[S,T]^{-1}C[S,\cdot]\rVert_{\max}$ is tied to the volume: it is at most $(s+1)\sigma_{s+1}(C)$ when $\lvert\det C[S,T]\rvert$ is
maximum. We used three standard kernel matrices of order $n=100$, each of full numerical rank well above $s$: the Cauchy matrix
$1/(x_i+y_j)$ with $x_i=i/n$, $y_j=(j-\frac12)/n$; the Gaussian kernel $\exp(-\lVert p_i-q_j\rVert^2/(2\cdot0.25^2))$; and the Laplace kernel
$\exp(-\lVert p_i-q_j\rVert)$; for the last two, $p_i$ and $q_j$ are independent uniform random points in the unit square. For each $s$ we computed the greedy solution
of cross approximation with complete pivoting (ACA, i.e., Gaussian elimination with complete pivoting, the standard greedy method for
volume maximization; see \cite{CortinovisKressnerMassei2020}), ACA followed by our local search, and $20$ local searches from
randomized starts, together with the optimal mixing bound $z(\alpha^*)$ (computed as in Experiment~2), the bound of Corollary~\ref{cor:cb} with the factorization bound,
and the singular-value bound. Table~\ref{tab:exp5} summarizes the results.

\begin{table}[ht]\centering\footnotesize\setlength{\tabcolsep}{3pt}
\caption{Experiment~4 (kernel matrices, $n=100$). The values of $\log\lvert\det C[S,T]\rvert$ for greedy cross approximation with complete pivoting (ACA), for ACA followed by local search (ACA+LS), and the best and worst of $20$ randomized local searches; skeleton error $\lVert C-C[\cdot,T]\,C[S,T]^{-1}C[S,\cdot]\rVert_{\max}$ divided by $\sigma_{s+1}(C)$ for ACA+LS and its range over the $20$ local optima; Spearman correlation $\rho$ between $\log\lvert\det\rvert$ and $\log(\text{error})$ over the $20$ local optima; and gaps to the best-known value of the optimal mixing bound $z(\alpha^*)$, of the bound of Corollary~\ref{cor:cb} (C--B, with the factorization bound), and of the singular-value bound.}\label{tab:exp5}
\begin{tabular}{lr|rrrr|rr|r|rrr}
kernel & $s$ & ACA & ACA+LS & best LS & worst LS & err.\ ACA+LS & err.\ range & $\rho$ & gap $z(\alpha^*)$ & gap C--B & gap s.v.\\\hline
cauchy & 4 & 4.85 & 5.51 & 5.51 & 5.51 & 0.10 & 0.13--0.13 & -- & 2.47 & 0.00 & 7.99\\
 & 8 & -12.84 & -11.67 & -11.65 & -11.65 & 0.14 & 0.11--0.12 & 0.67 & 3.89 & 0.04 & 13.23\\
 & 12 & -58.89 & -57.36 & -57.36 & -57.36 & 0.13 & 0.13--0.13 & 0.56 & 5.17 & 0.03 & 17.16\\
\hline
gauss & 5 & -0.11 & -0.11 & -0.14 & -0.35 & 0.12 & 0.12--0.15 & -0.40 & 4.66 & 0.63 & 13.01\\
 & 10 & -2.30 & -2.04 & -1.80 & -2.54 & 0.27 & 0.24--0.43 & -0.51 & 6.20 & 1.01 & 20.39\\
 & 20 & -20.19 & -18.25 & -18.16 & -19.98 & 0.54 & 0.42--0.83 & -0.59 & 6.88 & 2.17 & 28.10\\
 & 30 & -58.99 & -56.24 & -56.02 & -57.45 & 0.59 & 0.46--1.57 & -0.25 & 7.40 & 3.91 & 32.13\\
\hline
laplace & 5 & -2.05 & -2.05 & -2.35 & -3.65 & 0.21 & 0.20--0.29 & -0.13 & 3.96 & 0.66 & 12.27\\
 & 10 & -8.50 & -8.50 & -8.77 & -12.18 & 0.43 & 0.46--0.95 & -0.56 & 5.26 & 1.57 & 18.55\\
 & 20 & -27.42 & -27.36 & -29.77 & -32.63 & 0.82 & 0.89--2.16 & -0.38 & 5.68 & 2.87 & 24.67\\
 & 30 & -51.50 & -51.01 & -55.56 & -60.54 & 0.99 & 1.63--4.14 & -0.48 & 4.84 & 3.47 & 26.47\\
\end{tabular}
\end{table}

For the Gaussian and Laplace kernels the local-search landscape is rugged ($19$ or $20$ distinct local optima out of $20$ in every case), and
the volume matters for the downstream task: over the $20$ local optima, $\log\lvert\det\rvert$ and the logarithm of
the skeleton error are negatively correlated in every case (Spearman $\rho$ between $-0.13$ and $-0.59$), and the error varies by a
factor of up to about $3.4$ between local optima. Local search started from ACA beat the best of the $20$ randomized local searches in $\log\lvert\det\rvert$
in $5$ of these $8$ cases (by up to $4.5$ for the Laplace kernel) and was within $0.25$ in the other $3$, so it is the natural starting
point. (For the Cauchy matrix, all local optima have essentially the same volume, and the correlations are
not meaningful.) All errors are far below the worst-case factor $s+1$. The optimal mixing bound has gaps of about $2.5$ to $7.4$, much
smaller than those of the singular-value bound ($8$ to $32$), and it improved on $\min\{z(0),z(1)\}$ by $0.03$ to $0.44$. The bound of Corollary~\ref{cor:cb} is far stronger on these matrices: for the Cauchy matrix its gap is at most
$0.04$, so the best local optimum found is certified to be within $0.04$ of optimal in $\log\lvert\det\rvert$; and for the Gaussian and Laplace
kernels its gaps are $0.6$--$3.9$, typically a third or less of those of $z(\alpha^*)$, and smallest for small $s$.

\medskip
\noindent\emph{Experiment 5 (B\&B for $s<r$).}
We ran the B\&B of Section~\ref{sec:bb}, with a time limit of $120$ seconds, on the first random instance of each density from
Experiment~3 with $s\in\{5,10\}$, and on the kernel matrices of Experiment~4 with $s\le12$ (Cauchy) and $s=5$ (Gaussian and Laplace). For
the kernel matrices we used the Cauchy--Binet bound only, because there the linx-type bound is much weaker (Table~\ref{tab:exp5}) and its
root optimization is expensive. Table~\ref{tab:exp6} summarizes the results.

\begin{table}[ht]\centering\small
\caption{Experiment~5: B\&B for \ref{MADP} with $s<r$ (time limit $120$ seconds). Random instances: $n=50$, $r=25$ (first instance of each density from Experiment~3), node bound the smaller of the Cauchy--Binet and the optimally mixed linx-type bounds; kernel matrices: $n=100$, Cauchy--Binet bound only. LS: best of local search from ACA and ten randomized starts; B\&B: best solution found; gaps are upper bound minus the B\&B value, at the root and at termination.}\label{tab:exp6}
\begin{tabular}{lr|rr|rr|rr}
instance & $s$ & LS & B\&B & root gap & final gap & nodes & time (s)\\\hline
random, $d=0.25$ & 5 & 1.497 & 1.497 & 0.172 & 0 & 24 & 1.3\\
random, $d=0.25$ & 10 & 1.697 & 1.880 & 0.239 & 0 & 25 & 1.7\\
random, $d=0.50$ & 5 & 0.191 & 0.191 & 0.403 & 0 & 187 & 14.6\\
random, $d=0.50$ & 10 & -0.749 & -0.749 & 0.881 & 0.250 & 932 & 120.0\\
random, $d=1.00$ & 5 & -3.944 & -3.934 & 2.651 & 1.878 & 1465 & 120.0\\
random, $d=1.00$ & 10 & -7.639 & -7.392 & 3.751 & 3.299 & 1300 & 120.0\\
cauchy & 4 & 5.509 & 5.509 & 0.005 & 0 & 37 & 12.9\\
cauchy & 8 & -11.653 & -11.653 & 0.042 & 0.008 & 395 & 120.0\\
cauchy & 12 & -57.357 & -57.357 & 0.028 & 0.014 & 245 & 120.6\\
gauss & 5 & -0.111 & -0.111 & 0.631 & 0.631 & 394 & 120.0\\
laplace & 5 & -2.053 & -2.033 & 0.643 & 0.497 & 1007 & 120.1\\
\end{tabular}
\end{table}

The B\&B solved the random instances with $d=0.25$ ($s=5$ and $s=10$) and with $d=0.5$ and $s=5$ in at most $15$ seconds, and the Cauchy matrix with $s=4$ in $13$ seconds; for the Cauchy matrix with $s=8$ and $s=12$ the remaining gaps are below $0.015$.
In one of the solved instances ($d=0.25$, $s=10$), the optimum ($1.880$) is clearly better than the best of $11$ local searches ($1.697$).
On the dense random instances and the Gaussian and Laplace kernels the gaps remain large, but even there the B\&B often improves
on the local searches. To assess the ingredients, we also ran variants. Refactoring at every node, rather than restricting the root
factorization, reduced the total number of nodes on $11$ small random instances (verified against complete enumeration) from $1299$
to $254$. Adding the linx-type bound reduced the nodes for $d=0.25$ and $s=10$ from $207$ to $25$, and, for $d=0.5$ and $s=10$, it reduced
the final gap from about $1.2$ (in a $100$-second run without it) to $0.25$. Without variable fixing, the instance with $d=0.25$ and $s=10$ was not even certified after
$115{,}725$ nodes. Two further ideas did not pay off at the root: among the factorizations $F=U\Sigma^t$, $G=V\Sigma^{1-t}$ in
Theorem~\ref{thm:cb}, the balanced one ($t=\frac12$) was best in all cases tried; and mixing the Cauchy--Binet bound with the linx-type
bound in the sense of \cite{Mixing} (which is valid, because the Cauchy--Binet relaxation is an upper bound at binary points) improved on the
smaller of the two only when they were close (e.g., from $2.161$ to $2.151$), so taking the smaller suffices.

\medskip
\noindent\emph{Summary.}
Global optimization of the absolute determinant, which for $s=r$ is a pair of pure 0/1 D-Opt problems, can noticeably improve the
generalized inverses produced by the local searches of \cite{FampaLee2018ORL,XFLPsiam} on dense matrices, but rarely matters on sparse
ones. For $s<r$, where \ref{MADP} is no longer equivalent to \ref{MESP}, the local-search landscape on kernel matrices is rugged, and in
cross approximation a larger volume tends to give a smaller skeleton error, so global optimization is of genuine interest. Among the
bounds of Section~\ref{sec:general}, the linx-type bounds are best on sparse random instances, while the Cauchy--Binet reduction to
\ref{MESP} of Corollary~\ref{cor:cb} is best on dense random instances and much the best on kernel matrices; combining them in a
B\&B solves sparse random instances and some kernel instances to optimality, and sometimes finds solutions better than local search.


\section{Outlook}\label{sec:outlook}

\noindent\emph{Stronger bounds for $s<r$.}
The B\&B of Section~\ref{sec:bb} solves sparse random and some kernel instances, but dense random instances and smooth kernels (Gaussian,
Laplace) remain out of reach, with root gaps of about $0.6$ or more that the branching barely closes. Natural directions are to optimize
over the factorizations $(F\Psi^{1/2},G\Psi^{-1/2})$ in Theorem~\ref{thm:cb}, which by Theorem~\ref{thm:exact} can make the bound tight for
any single $(S,T)$ (powers of $\Sigma$ did not help), to apply
other \ref{MESP} bounds in Corollary~\ref{cor:cb} (e.g., BQP-type bounds, which were strong for the related matrices of \cite{MESP2DOPT}),
and to find branching rules that act on rows and columns jointly.

\medskip
\noindent\emph{Global optimization in the ah-symmetric case.}
For 1-norm-minimizing ah-symmetric reflexive generalized inverses (see Section~\ref{sec:approx}), the local searches of
\cite{XFLPsiam,FLPXjogo} choose an arbitrary set of $r$ linearly independent rows and then search over
$r\times r$ submatrices within those rows. By Theorem~\ref{thm:sr}, globally solving that search is a single instance of \ref{MESP}
on $GG^\top$ of the 0/1 D-Opt type of Remark~\ref{rem:dopt}; and choosing the rows as well, i.e., solving \ref{MADP} over the whole
matrix, gives the pair of instances on $FF^\top$ and $GG^\top$. So the ah-symmetric case can be treated with the same tools, and it would
be interesting to see whether global optimization pays off there as it does on dense instances in Experiment~1.


\medskip
\noindent {\bf Acknowledgments.}
This material is based upon work supported by the National Science Foundation under Grant No. DMS-1929284 while the authors
were in residence at the Institute for Computational and Experimental Research in Mathematics in Providence, RI, during the
``Maximum-Entropy Sampling: Mathematics and Algorithms'' Collaborate@ICERM program.
M. Fampa was supported in part by CNPq grant 307167/2022-4.
J. Lee was supported in part by AFOSR grant FA9550-22-1-0172.
During the preparation of this work, the authors used Claude to assist in
developing and checking the work. The authors take full responsibility for
the content of the article.

\bibliographystyle{alpha}
\bibliography{Bib}
\end{document}